\pdfoutput=1
\documentclass[11pt,a4paper]{article}

\usepackage[T1]{fontenc}
\usepackage[utf8]{inputenc}
\usepackage{lmodern}
\usepackage[margin=2.2cm]{geometry}
\usepackage{amsmath,amssymb,amsthm,bm}
\usepackage{booktabs,array,multirow,longtable}
\usepackage{graphicx}
\usepackage{caption}
\usepackage{algorithm}
\usepackage{algpseudocode}
\usepackage{enumitem}
\usepackage[dvipsnames]{xcolor}
\usepackage[colorlinks=true,linkcolor=NavyBlue,citecolor=NavyBlue,urlcolor=NavyBlue]{hyperref}
\usepackage{mathtools}
\mathtoolsset{showonlyrefs=true,showmanualtags=true}
\theoremstyle{plain}
\newtheorem{theorem}{Theorem}
\newtheorem{proposition}{Proposition}
\newtheorem{lemma}{Lemma}

\theoremstyle{definition}
\newtheorem{definition}{Definition}
\newtheorem{assumption}{Assumption}

\newcommand{\dd}{\,\mathrm{d}}
\newcommand{\R}{\mathbb{R}}

\newcommand{\I}{\mathbf{I}}
\newcommand{\diag}{\operatorname{diag}}
\newcommand{\tr}{\operatorname{tr}}
\newcommand{\rank}{\operatorname{rank}}
\newcommand{\adj}{\operatorname{adj}}

\title{\textbf{Codimension-two grazing bifurcations and complete degeneracy\\in multi-degree-of-freedom rigid impact pairs via\\unimodular center-of-mass--relative coordinates}}
\author{Yumu Lu\thanks{Baise University, Baise 533000, Guangxi, China. Corresponding author email: \texttt{looym3854@gmail.com}.}}
\date{}

\begin{document}

\maketitle

\section*{Highlights}
\begin{itemize}[leftmargin=2em,itemsep=2pt]
  \item Unimodular $W$-coordinates ($|\det\mathbf{S}_W|=\det\mathbf{T}_W=1$) simultaneously diagonalize $\mathbf{M}_W$ and the impact Jacobian $Dg_W=\diag(1,-r,1,\dots,1)$, reducing off-diagonal impact couplings from 2 (absolute) and 1 (semi-relative) to 0.
  \item The codimension-two grazing coefficient $\xi_n=(1+r)a_+^*g(nT)$ is strictly invariant across all three coordinate frames and identically equal for both Poincaré and zero-time discontinuity mappings.
  \item An exact characteristic equation $P_n(\lambda)+(1+r)\kappa N_n(\lambda)=0$ bridges smoothly to the four-stage impact-map Laurent coefficient $\kappa_m(\omega^*)=(1+r)a_+^*g(2mT)$ to machine precision ($2.51\times 10^{-16}$--$6.49\times 10^{-15}$).
  \item For $p\ge 2$ participating relative modes, $\xi_n=0$ is only weakly degenerate ($O(z^{-1/2})$ conjugate divergence inducing grazing tori and Neimark--Sacker bifurcations); complete degeneracy requires codimension $p+1$.
  \item Symmetry-breaking mass mismatch produces $\kappa_c\propto\varepsilon^{-2}$, $z_c\propto\varepsilon^2$, and $\Delta_c\propto\varepsilon^4$, while the piecewise-exponential $W$-solver runs $14.43\times$--$24.02\times$ faster than adaptive RK45 with events.
\end{itemize}

\begin{abstract}
This paper develops a self-contained analytical and computational framework for codimension-two grazing bifurcations, weak-degeneracy torus generation, and complete degeneracy in general $n$-degree-of-freedom forced linear systems with unilateral rigid impacts between two moving masses. Introducing unimodular center-of-mass--relative coordinates $W$ ($|\det\mathbf{S}_W|=1$, $\det\mathbf{T}_W=1$), we straighten the moving constraint $x_2-x_1=b$ into a fixed hyperplane $y=b$ while simultaneously diagonalizing the mass matrix $\mathbf{M}_W$ and the impact Jacobian $Dg_W=\diag(1,-r,1,\dots,1)$, thereby eliminating all off-diagonal restitution couplings (from 2 in absolute coordinates and 1 in semi-relative coordinates to 0). We prove that the codimension-two grazing indicator $\xi_n=(1+r)a_+^*g(nT)$, where $g(t)$ denotes the relative-displacement impulse response, is strictly invariant across absolute, semi-relative, and $W$ frames and satisfies $\mathrm{PDM}=\mathrm{ZDM}$ at leading order. Exploiting piecewise-linear exact flows and a rank-one saltation decomposition $\mathbf{S}=\mathbf{S}_0-(1+r)\kappa\widehat{\mathbf{w}}_W\mathbf{e}_x^\top$ ($\kappa=a_+/z$), we derive closed-form single-impact $nT$-periodic orbits and an exact characteristic equation $P_n(\lambda)+(1+r)\kappa N_n(\lambda)=0$ in which the orbit enters solely through $\kappa$. Using Markov parameters and Vandermonde rank arguments, we show that whenever $p\ge 2$ relative modes participate, $\xi_n=0$ constitutes only a weak degeneracy characterized by $O(z^{-1/2})$ diverging multipliers and Neimark--Sacker (NS) cutoff, whereas continuous emergence of stable single-impact motion from grazing requires complete degeneracy $g(jnT)=0$ ($j=1,\dots,2n$) of codimension $p+1$. Under mass symmetry breaking of amplitude $\varepsilon$, critical boundaries scale as $\kappa_c\propto\varepsilon^{-2}$, $z_c\propto\varepsilon^2$, and $\Delta_c\propto\varepsilon^4$. Six analytical--numerical verifications (V1--V6) and three engineering benchmarks---a symmetry-breaking impact pair (BM-1A), adjacent-building seismic pounding (BM-1B), and a 3-DOF internally impacting gear chain with $p=3$ (BM-1C)---confirm agreement between characteristic-polynomial roots and $\mathbf{S}\mathbf{E}_n$ to $5.56\times 10^{-16}$--$1.75\times 10^{-14}$ (and $1.09\times 10^{-9}$--$5.31\times 10^{-9}$ against event-driven finite differences), exact Laurent bridging to $2.51\times 10^{-16}$--$6.49\times 10^{-15}$, signed dissipation identities with $2\ln r$ to $3.55\times 10^{-14}$--$8.03\times 10^{-5}$, and solver speedups of $14.43\times$--$24.02\times$ over RK45.
\end{abstract}

\noindent\textbf{Keywords:} Rigid impact pair; Center-of-mass--relative coordinates; Codimension-two grazing bifurcation; Exact characteristic equation; Complete degeneracy; Neimark--Sacker bifurcation

\section{Introduction}

\subsection{Grazing bifurcations and discontinuity mapping theory}

Clearance impacts in mechanical assemblies represent canonical piecewise-smooth dynamical systems. Shaw and Holmes~\cite{shaw1983} analyzed bifurcations of a periodically forced piecewise-linear oscillator and highlighted how zero-velocity grazing contact destroys local smoothness. Nordmark~\cite{nordmark1991} subsequently formulated the zero-time discontinuity mapping (ZDM), establishing the square-root singularity governing grazing bifurcations in rigid impact oscillators.

Multi-degree-of-freedom (MDOF) and two-parameter investigations developed rapidly thereafter. Fredriksson and Nordmark~\cite{fredriksson1997} extended the grazing normal form to MDOF oscillators impacting fixed stops. Dankowicz and Zhao~\cite{dankowicz2005} performed local analyses of codimension-one and codimension-two grazing bifurcations in impact microactuators, Thota et al.~\cite{thota2006} mapped codimension-two points along grazing curves in single-degree-of-freedom systems, and Zhao and Dankowicz~\cite{zhao2006} unfolded degenerate grazing dynamics under two-parameter perturbations. Kowalczyk et al.~\cite{kowalczyk2006} classified two-parameter discontinuity-induced bifurcations of limit cycles and open problems, while di Bernardo et al.~\cite{dibernardo2008} unified ZDM, Poincaré discontinuity mapping (PDM), and saltation matrices into a systematic piecewise-smooth framework.

\subsection{Relative coordinates and degenerate grazing in MDOF systems}

When impact occurs between two moving masses (an impact pair), the switching surface translates simultaneously with both coordinates, rendering absolute-coordinate derivations cumbersome. M\"uller~\cite{muller1995} formulated the discontinuity-transition Jacobian framework for computing Lyapunov exponents in non-smooth systems, which Li et al.~\cite{li2011} adapted in semi-relative coordinates for a two-sided free-ball impact damper without addressing grazing indicators or codimension-two degeneracy. On degenerate grazing conditions, Kundu et al.~\cite{kundu2011} characterized the ``vanishing singularity'' in 1-DOF hard impacting oscillators via local trace and determinant conditions, without separating weak from complete degeneracy in $p\ge 2$ moving pairs; Li et al.~\cite{li2015ddns} analyzed codimension-two grazing bifurcations in a 3-DOF oscillator with fixed symmetrical constraints; Yin et al.~\cite{yin2018} introduced higher-order ZDMs to resolve local branches near degenerate grazing points; and Yin et al.~\cite{yin2018jcnd,yin2019} reported Neimark--Sacker (NS) bifurcations near degenerate grazing in 2-DOF and 3-DOF fixed-stop oscillators. These studies remain confined to fixed stops or perturbative local expansions, rather than deriving a global characteristic polynomial in unimodular $W$-coordinates for moving unilateral impact pairs $x_2-x_1=b$ that reveals the exact $O(z^{-1/2})$ conjugate divergence underlying near-grazing NS bifurcations. In the author's 2017 master's thesis, a two-degree-of-freedom fixed-wall grazing criterion $\xi_n=-(R+1)a_1^*\Phi_{12}^n$ was also derived, though neither simplified into an explicit modal sum nor extended to moving impact pairs.

Recent non-smooth dynamics studies have pushed toward finer multi-parameter structures and coupled mechanics. Serdukova et al.~\cite{serdukova2023} employed relative coordinates in vibro-impact pairs to analyze competition between smooth and non-smooth bifurcations and their ghosts, focusing on codimension-one grazing. Li et al.~\cite{li2021sv} investigated periodic and chaotic regimes of a 2-DOF oscillator with two-sided constraints, and Li et al.~\cite{li2021cnsns} examined global dynamics combining elastic impacts, rigid impacts, and dry friction. Fu~\cite{fu2021} established existence intervals for period-1 single-impact orbits after soft-impact grazing, while Wang et al.~\cite{wang2021} constructed an impact-to-impact mapping for stochastic vibro-impact response. Luo and Du~\cite{luo2023} uncovered complex periodic cascades induced by double grazing with dual rigid stops, and Ma and Du~\cite{ma2024} analyzed grazing--sliding bifurcations in a dry-friction belt oscillator. Li et al.~\cite{li2025ijbc} tracked grazing-induced evolutions of coexisting orbits with an adjustable rigid wall, Luo et al.~\cite{luo2026} extended grazing analysis to two-frequency quasi-periodic forcing, and Lima and Perdigão~\cite{lima2026} compared ZDM and PDM structures near regular grazing points of order $2k$.

Three concrete gaps remain open. First, for unilateral rigid impacts $x_2-x_1=b$ between moving masses, semi-relative coordinates retain an off-diagonal restitution coupling and destroy mass-matrix diagonality; a unimodular coordinate system that simultaneously diagonalizes both matrices, accompanied by a proof of three-frame invariance for $\xi_n$, is still lacking. Second, low-dimensional rank-1 ZDM truncations omit higher-dimensional smooth couplings, obscuring the essential distinction between weak degeneracy ($\xi_n=0$ for $p\ge 2$) and complete degeneracy ($N_n\equiv 0$), and leaving the exact characteristic polynomial disconnected from the four-stage impact-map Laurent spectrum. Third, unified benchmarks spanning symmetry-breaking scaling laws, adjacent-building pounding branch fold-overs, and 3-DOF ($p=3$) internal impact pairs with verified high-dimensional Lyapunov spectra and solver efficiency ablations are scarce. Table~\ref{tab:lit_compare} summarizes how the present work compares with representative studies.

\begin{table}[htbp]
\centering\small
\caption{Comparison between representative grazing/relative-coordinate studies and the present framework.}
\label{tab:lit_compare}
\resizebox{\linewidth}{!}{%
\begin{tabular}{lccccccc}
\toprule
Reference & Constraint & Rel./$W$ coords. & Closed-form $\xi_n$ & Exact char. eq. & Weak vs. complete deg. & 3-DOF ($p=3$) & $2n$D LE + dissip. \\
\midrule
Shaw and Holmes (1983) & Fixed 1-sided & No (1-DOF) & No & No & No & No & No \\
Nordmark (1991) & Fixed 1-sided & No (1-DOF) & No (ZDM) & No & No & No & No \\
Fredriksson and Nordmark (1997) & Fixed 1-sided & No & No (MDOF ZDM) & No & No & Partial & No \\
Dankowicz and Zhao (2005) & Fixed 1-sided & No & No (local) & No & Codim-2 & No & No \\
di Bernardo et al. (2008) & General rigid & No & No (saltation) & No & Classification & Framework & No \\
Kundu et al. (2011) & Fixed 1-sided & No (1-DOF) & Vanishing sing. & No & 1-DOF only & No & No \\
Li et al. (2011) & Moving 2-sided & Semi-rel. (1 off-diag) & No & No & No & No & 4D (no $\xi_n$) \\
Li et al. (2015) & Fixed sym. & No & Local 3-DOF & No & Codim-2 & Yes (fixed) & No \\
Yin et al. (2018a, 2018b, 2019) & Fixed 1-sided & No & No (HO-ZDM) & No & Numerical/NS & Yes (fixed) & No \\
Serdukova et al. (2023) & Moving pair & Semi-rel. & No (codim-1) & No & No & No & No \\
Luo and Du (2023) & Fixed 2-sided & No & No & No & Double grazing & No & No \\
Lima and Perdigão (2026) & General rigid & No & No (order $2k$) & No & High-order reg. & No & No \\
\textbf{Present work} & \textbf{Moving 1-sided} & \textbf{Unimodular $W$ (0)} & \textbf{Yes (invariant)} & \textbf{Yes ($\kappa$-chart)} & \textbf{Yes (codim $p+1$)} & \textbf{Yes (internal)} & \textbf{4D/6D + $2\ln r$} \\
\bottomrule
\end{tabular}
}
\end{table}

\subsection{Engineering application context}

Three unilateral rigid impact-pair benchmarks represent distinct engineering applications sharing linear inter-structural coupling with a single rigid clearance stop:
\begin{itemize}[leftmargin=2em,itemsep=2pt]
  \item \textbf{BM-1A (weakly coupled symmetric/asymmetric impact pair and VI-NES)}: Li et al.~\cite{li2022nd} developed an electromagnetic vibro-impact nonlinear energy sink (VI-NES) for dual vibration absorption and energy harvesting, Farid~\cite{farid2023} studied a hybrid cubic vibro-impact oscillator and NES, and Di Egidio et al.~\cite{diegidio2024} combined a TMD with a VI-NES for seismic frame protection. Youssef et al.~\cite{youssef2025} applied impact maps to an asymmetric VI-NES with dry friction, Fang et al.~\cite{fang2025} investigated VI-NES control of weakly coupled 2-DOF linear oscillators, and Abdollahi and Malekzadeh~\cite{abdollahi2026} integrated an inerter TMD in parallel with a VI-NES. BM-1A uses two identical grounded oscillators linked by a coupling spring and tunable mass mismatch $\varepsilon$ to isolate the transition from exact symmetry ($p=1$) to weak asymmetry ($p=2$).
  \item \textbf{BM-1B (seismic pounding of adjacent buildings)}: Severe earthquakes induce unilateral rigid pounding between adjacent structures separated by narrow seismic gaps. Sobhi and Far~\cite{sobhi2022} evaluated pounding amplification with dynamic soil--structure interaction, and Sadeghi-Movahhed et al.~\cite{sadeghi2024} assessed how structural flexibility governs pounding severity in adjacent base-isolated buildings. BM-1B adopts an unequal-mass, unequal-stiffness, asymmetrically forced 2-DOF chain with non-classical damping ($p=2$).
  \item \textbf{BM-1C (3-DOF multi-stage geared chain with internal backlash)}: Huang et al.~\cite{huang2021} examined bifurcation and chaos of a spur gear pair with fractal backlash, Mélot et al.~\cite{melot2023} formulated vibro-impact dynamics of large-scale geared systems, and Xu et al.~\cite{xu2022mssp} controlled NS bifurcations in a 3-DOF impact system with clearances. BM-1C applies an internal unilateral constraint between the first two masses of a 3-DOF chain ($p=3$) to test codimension-4 complete degeneracy and 6D Lyapunov exponent computations.
\end{itemize}

\subsection{Main contributions and organization}

This manuscript delivers four self-contained contributions without reliance on any companion submission:
\begin{enumerate}[leftmargin=2em,itemsep=2pt]
  \item \textbf{Unimodular $W$-coordinates and functional-impulse equivalence}: Simultaneous diagonalization of $\mathbf{M}_W$ and $Dg_W=\diag(1,-r,1,\dots,1)$ unified with the general impulse vector $\mathbf{w}=\mathbf{M}^{-1}\mathbf{e}/(\mathbf{e}^\top\mathbf{M}^{-1}\mathbf{e})$ (Theorem~\ref{thm:simultaneous_diag}), paired with a piecewise-exponential event solver featuring grazing-extremum and chattering-to-sticking detection (Algorithm~\ref{alg:exact_sim}).
  \item \textbf{Invariant grazing indicator and exact characteristic equation}: Proof that $\xi_n=(1+r)a_+^*g(nT)$ is strictly invariant across absolute, semi-relative, and $W$ frames with $\mathrm{PDM}=\mathrm{ZDM}$ (Theorem~\ref{thm:invariance}), exact closed-form single-impact $nT$-periodic orbits (Theorem~\ref{thm:orbit}), and the linear-in-$\kappa$ characteristic equation $P_n(\lambda)+(1+r)\kappa N_n(\lambda)=0$ (Theorem~\ref{thm:char}).
  \item \textbf{Weak vs.\ complete degeneracy and Laurent bridging}: Markov-parameter proof that $p\ge 2$ yields only weak degeneracy with $O(z^{-1/2})$ diverging multipliers (Theorem~\ref{thm:asym}) while complete degeneracy has codimension $p+1$ (Theorem~\ref{thm:complete}), together with the exact identity $\kappa_m(\omega^*)=(1+r)a_+^*g(2mT)$ and signed dissipation law with $2\ln r$ (Theorem~\ref{thm:laurent_bridge}).
  \item \textbf{Comprehensive verification and engineering ablation}: All six assertions V1--V6 verified to machine or optimal finite-difference precision, complete scaling/branch/6D-LE studies across BM-1A/1B/1C, and $14.43\times$--$24.02\times$ speedups over adaptive RK45 event integration.
\end{enumerate}

Section~2 presents the mechanical model, $W$-coordinate reduction, and event-driven solver. Section~3 establishes the discontinuity-mapping invariance, closed-form orbits, exact characteristic equation, degeneracy theorems, and four-stage Laurent bridge. Section~4 reports V1--V6 verifications, benchmark results, solver ablation, and clearance-design implications. Section~5 concludes, and Appendix~A provides the Markov induction proof, explicit matrices, and full root listings.

\section{Mechanical model and unimodular $W$-coordinate reduction}

\subsection{General $n$-DOF unilateral rigid impact-pair model}

Consider a forced linear system of $n\ge 2$ lumped masses with generalized displacements $\mathbf{x}=(x_1,\dots,x_n)^\top\in\R^n$ and velocities $\mathbf{v}=\dot{\mathbf{x}}\in\R^n$. The mass matrix $\mathbf{M}=\diag(m_1,\dots,m_n)$ is symmetric positive definite, and $\mathbf{K},\mathbf{C}\in\R^{n\times n}$ are real symmetric. Free-flight motion obeys
\begin{equation}\label{eq:abs_ode}
\mathbf{M}\ddot{\mathbf{x}}+\mathbf{C}\dot{\mathbf{x}}+\mathbf{K}\mathbf{x}=\mathbf{F}\sin\theta,\qquad \dot{\theta}=\omega,
\end{equation}
where $\mathbf{F}\in\R^n$ is the forcing amplitude, $\omega>0$ is the driving frequency, $\theta=\omega t+\tau\pmod{2\pi}$, and $T=2\pi/\omega$. With $\mathbf{e}=(-1,1,0,\dots,0)^\top\in\R^n$, the relative displacement and velocity between $m_1$ and $m_2$ are $y=\mathbf{e}^\top\mathbf{x}=x_2-x_1$ and $z=\dot{y}=\mathbf{e}^\top\mathbf{v}=v_2-v_1$. For any arbitrary pair $(i,j)$ ($1\le i<j\le n$) in a multi-body chain subject to $x_j-x_i\le b$, taking $\mathbf{e}=\mathbf{e}_j-\mathbf{e}_i$ and permuting indices $(i,j)$ to the first two slots preserves every formula below without loss of generality.

The admissible domain is $y\le b$ ($b>0$), with impact manifold $\Sigma_+=\{(\mathbf{x},\mathbf{v},\theta)\mid y=b,\;z>0\}$. An impact at $z^->0$ imparts impulse $\Lambda>0$ along $-\mathbf{e}$ so that $\mathbf{M}(\mathbf{v}^+-\mathbf{v}^-)=-\Lambda\mathbf{e}$. Enforcing Newton's restitution law $z^+=-rz^-$ ($0<r\le 1$) gives $\Lambda=(1+r)z^-/(\mathbf{e}^\top\mathbf{M}^{-1}\mathbf{e})$ and the unified impact rule
\begin{equation}\label{eq:impact_law}
\mathbf{v}^+=\mathbf{v}^--(1+r)z^-\mathbf{w},\qquad \mathbf{w}=\frac{\mathbf{M}^{-1}\mathbf{e}}{\mathbf{e}^\top\mathbf{M}^{-1}\mathbf{e}},\qquad \mathbf{e}^\top\mathbf{w}=1.
\end{equation}
Setting $\alpha_1=m_1/(m_1+m_2)$ and $\alpha_2=m_2/(m_1+m_2)$ ($\alpha_1+\alpha_2=1$) yields $\mathbf{w}=(-\alpha_2,\alpha_1,0,\dots,0)^\top$. Local momentum $m_1v_1+m_2v_2$ is strictly conserved across impacts, and the kinetic-energy jump satisfies
\begin{equation*}
\Delta E_k=\frac{1}{2}(\mathbf{v}^+)^\top\mathbf{M}\mathbf{v}^+-\frac{1}{2}(\mathbf{v}^-)^\top\mathbf{M}\mathbf{v}^-
=-\Lambda z^-+\frac{1}{2}\Lambda^2\mathbf{e}^\top\mathbf{M}^{-1}\mathbf{e}
=-\frac{1-r^2}{2\mathbf{e}^\top\mathbf{M}^{-1}\mathbf{e}}(z^-)^2\le 0,
\end{equation*}
vanishing only in the elastic limit $r=1$. Following complete chattering, the pair enters constrained sticking ($y\equiv b,\;z\equiv 0$) governed by $\mathbf{M}\ddot{\mathbf{x}}+\mathbf{C}\dot{\mathbf{x}}+\mathbf{K}\mathbf{x}=\mathbf{F}\sin\theta-F_N(t)\mathbf{e}$ with normal contact force
\begin{equation*}
F_N(t)=\frac{\mathbf{e}^\top\mathbf{M}^{-1}(\mathbf{F}\sin\theta-\mathbf{C}\dot{\mathbf{x}}-\mathbf{K}\mathbf{x})}{\mathbf{e}^\top\mathbf{M}^{-1}\mathbf{e}}\ge 0,
\end{equation*}
yielding the constrained ODE $\ddot{\mathbf{x}}=(\I_n-\mathbf{w}\mathbf{e}^\top)\mathbf{M}^{-1}(\mathbf{F}\sin\theta-\mathbf{C}\dot{\mathbf{x}}-\mathbf{K}\mathbf{x})$ until $F_N(t)$ drops below zero.

\begin{assumption}\label{ass:basic}
Throughout this paper: (i) $m_i>0$, $0<r\le 1$, and $\omega>0$; (ii) the unconstrained first-order matrix $\mathbf{A}_W$ is Hurwitz, ensuring a unique stable smooth periodic particular solution; (iii) impacts are instantaneous and frictionless, transitioning to constrained sticking $y\equiv b,\;z\equiv 0$ upon complete chattering.
\end{assumption}

\begin{figure}[htbp]
\centering
\includegraphics[width=0.95\linewidth]{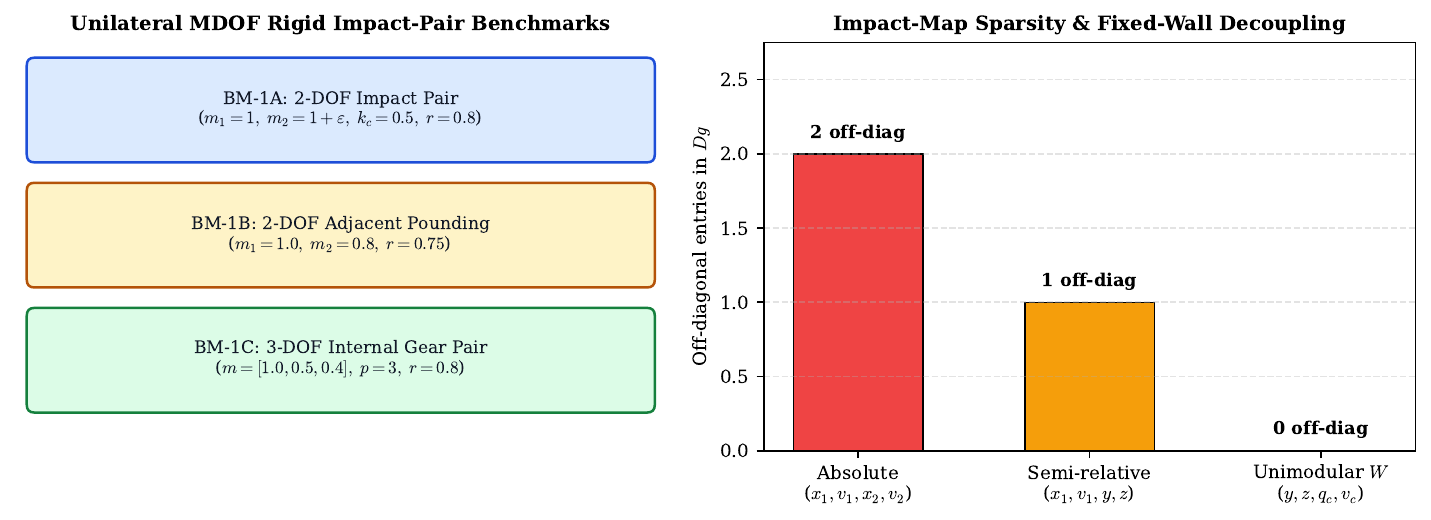}
\caption{Schematics of the three unilateral rigid impact-pair benchmarks (BM-1A, BM-1B, BM-1C) and off-diagonal coupling counts of the impact Jacobian in absolute ($2$), semi-relative ($1$), and unimodular $W$ ($0$) coordinates.}
\label{fig:models_coords}
\end{figure}

Table~\ref{tab:bm_params} lists all parameters for BM-1A, BM-1B, and BM-1C, and Fig.~\ref{fig:models_coords} sketches the model topologies alongside the Jacobian sparsity reduction. Note that BM-1A uses $\mathbf{F}=[-1.0,0.0]^\top$ with $\mathbf{e}=[-1,1]^\top$, which by reflection symmetry produces identical scalar dynamics to $\mathbf{F}=[1.0,0.0]^\top$ with $\mathbf{e}=[1,-1]^\top$ while allowing all three benchmarks to share the exact same transformation matrix $\mathbf{S}_W$.

\begin{table}[htbp]
\centering\small
\caption{Physical parameters of the three unilateral rigid impact-pair benchmarks.}
\label{tab:bm_params}
\resizebox{\linewidth}{!}{%
\begin{tabular}{llcccl}
\toprule
Benchmark & Engineering context (modes $p$) & Masses $\mathbf{m}$ & $r$ & Forcing $\mathbf{F}$ & Stiffness $\mathbf{K}$ and damping $\mathbf{C}$ \\
\midrule
BM-1A & Impact pair / VI-NES ($p=1\to 2$) & $[1.0,\,1.0+\varepsilon]$ & $0.80$ & $[-1.0,\,0.0]$ &
$\mathbf{K}=\begin{bmatrix}1.5 & -0.5\\ -0.5 & 1.5\end{bmatrix},\;\mathbf{C}=0.04\mathbf{K}$ \\[10pt]
BM-1B & Adjacent-building pounding ($p=2$) & $[1.0,\,0.8]$ & $0.75$ & $[1.0,\,0.35]$ &
$\mathbf{K}=\begin{bmatrix}1.15 & -0.15\\ -0.15 & 2.35\end{bmatrix},\;\mathbf{C}=\begin{bmatrix}0.07 & -0.01\\ -0.01 & 0.09\end{bmatrix}$ \\[10pt]
BM-1C & 3-DOF gear chain ($p=3$) & $[1.0,\,0.5,\,0.4]$ & $0.80$ & $[1.0,\,0.2,\,0.0]$ &
$\mathbf{K}=\begin{bmatrix}1.6 & -0.6 & 0\\ -0.6 & 1.8 & -1.2\\ 0 & -1.2 & 2.0\end{bmatrix},\;\mathbf{C}=\begin{bmatrix}0.08 & -0.03 & 0\\ -0.03 & 0.07 & -0.04\\ 0 & -0.04 & 0.06\end{bmatrix}$ \\
\bottomrule
\end{tabular}
}
\end{table}

\subsection{Unimodular $W$-coordinates and simultaneous diagonalization}

In two degrees of freedom, the impact Jacobians in absolute coordinates $X_{\mathrm{abs}}=(x_1,v_1,x_2,v_2)^\top$ and semi-relative coordinates $X_{\mathrm{rel}}=(x_1,v_1,y,z)^\top$ read
\begin{equation*}
Dg_{\mathrm{abs}}=\begin{bmatrix}
1&0&0&0\\
0&1-(1+r)\alpha_2&0&(1+r)\alpha_2\\
0&0&1&0\\
0&(1+r)\alpha_1&0&1-(1+r)\alpha_1
\end{bmatrix},\qquad
Dg_{\mathrm{rel}}=\begin{bmatrix}
1&0&0&0\\
0&1&0&(1+r)\alpha_2\\
0&0&1&0\\
0&0&0&-r
\end{bmatrix}.
\end{equation*}
Absolute coordinates have a moving constraint and 2 off-diagonal entries in $Dg_{\mathrm{abs}}$; semi-relative coordinates straighten the wall to $y=b$ but leave 1 off-diagonal coupling $(1+r)\alpha_2$ in $Dg_{\mathrm{rel}}$ and make $\mathbf{M}_{\mathrm{rel}}=\begin{bmatrix}m_1+m_2&m_2\\m_2&m_2\end{bmatrix}$ non-diagonal.

Introducing the local center-of-mass displacement $q_c=\alpha_1 x_1+\alpha_2 x_2$ and relative displacement $y=x_2-x_1$, define $\mathbf{q}_W=\mathbf{S}_W\mathbf{x}=(y,q_c,x_3,\dots,x_n)^\top$ via
\begin{equation}\label{eq:SW_def}
\mathbf{S}_W=\begin{bmatrix}-1 & 1 & \mathbf{0}\\ \alpha_1 & \alpha_2 & \mathbf{0}\\ \mathbf{0} & \mathbf{0} & \I_{n-2}\end{bmatrix},\qquad
\mathbf{S}_W^{-1}=\begin{bmatrix}-\alpha_2 & 1 & \mathbf{0}\\ \alpha_1 & 1 & \mathbf{0}\\ \mathbf{0} & \mathbf{0} & \I_{n-2}\end{bmatrix}.
\end{equation}
With first-order state $W=(y,z,q_c,v_c,x_3,v_3,\dots,x_n,v_n)^\top\in\R^{2n}$ ($v_c=\alpha_1 v_1+\alpha_2 v_2$), lifting $\mathbf{S}_W$ to both position and velocity slots yields $W=\mathbf{T}_W X_{\mathrm{abs}}$.

\begin{theorem}[Simultaneous diagonalization and functional-impulse equivalence]\label{thm:simultaneous_diag}
Assume $m_i>0$ and $0<r\le 1$, with $\mathbf{S}_W$ and $\mathbf{T}_W$ defined by Eq.~\eqref{eq:SW_def}. Then:
\begin{enumerate}[label=(\roman*),leftmargin=2em,itemsep=2pt]
  \item \textbf{Unimodularity}: $\det\mathbf{S}_W=-1$ ($|\det\mathbf{S}_W|=1$) and $\det\mathbf{T}_W=(\det\mathbf{S}_W)^2=+1$.
  \item \textbf{Diagonal mass matrix}: $\mathbf{M}_W=\mathbf{S}_W^{-\top}\mathbf{M}\mathbf{S}_W^{-1}=\diag(m_{\mathrm{red}},\,m_{\mathrm{tot}},\,m_3,\dots,m_n)$, where $m_{\mathrm{red}}=m_1m_2/(m_1+m_2)$ and $m_{\mathrm{tot}}=m_1+m_2$.
  \item \textbf{Collapsed impulse and diagonal impact Jacobian}: The vector $\mathbf{w}$ in Eq.~\eqref{eq:impact_law} satisfies $\mathbf{S}_W\mathbf{w}=\mathbf{e}_1=(1,0,\dots,0)^\top$. The fixed impact plane is $y=b$, and the linear impact map $W^+=Dg_W W^-$ has Jacobian
  \begin{equation}\label{eq:DgW_diag}
  Dg_W=\I_{2n}-(1+r)\widehat{\mathbf{w}}_W\mathbf{e}_v^\top=\diag(1,-r,1,1,\dots,1),
  \end{equation}
  where $\mathbf{e}_x=(1,0,\dots,0)^\top$ and $\mathbf{e}_v=\widehat{\mathbf{w}}_W=(0,1,0,\dots,0)^\top\in\R^{2n}$.
  \item \textbf{Trace invariance and constrained-flow simplification}: The free-flight ODE transforms to
  \begin{equation}\label{eq:W_ode}
  \dot{W}=\mathbf{F}_W(W,\theta)=\mathbf{A}_W W+\mathbf{b}_W\sin\theta,\qquad \dot{\theta}=\omega,
  \end{equation}
  with $\tr(\mathbf{A}_W)=\tr(\mathbf{A}_{\mathrm{abs}})=-\tr(\mathbf{M}^{-1}\mathbf{C})$. Constrained sticking reduces to setting $\dot{y}=\dot{z}=0$ while $F_{W,2}(W,\theta)\ge 0$.
\end{enumerate}
\end{theorem}

\begin{proof}
Direct evaluation gives $\det\mathbf{S}_W=-\alpha_2-\alpha_1=-1$, and permuting position/velocity slots renders $\mathbf{T}_W$ similar to $\diag(\mathbf{S}_W,\mathbf{S}_W)$, so $\det\mathbf{T}_W=(-1)^2=+1$. Expanding the upper-left $2\times 2$ block of $\mathbf{S}_W^{-\top}\mathbf{M}\mathbf{S}_W^{-1}$ cancels off-diagonal entries $-\alpha_2 m_1+\alpha_1 m_2=0$ and leaves $\diag(m_{\mathrm{red}},m_{\mathrm{tot}})$. Left-multiplying $\mathbf{w}=(-\alpha_2,\alpha_1,0,\dots,0)^\top$ by $\mathbf{S}_W$ yields $(\alpha_2+\alpha_1,-\alpha_1\alpha_2+\alpha_2\alpha_1,0,\dots,0)^\top=\mathbf{e}_1$, so $\mathbf{e}_x^\top W=y$, $\mathbf{e}_v^\top W=z$, and $\widehat{\mathbf{w}}_W=\mathbf{e}_v$, proving Eq.~\eqref{eq:DgW_diag}. Finally, pre-multiplying Eq.~\eqref{eq:abs_ode} by $\mathbf{S}_W^{-\top}$ yields $\mathbf{M}_W\ddot{\mathbf{q}}_W+\mathbf{C}_W\dot{\mathbf{q}}_W+\mathbf{K}_W\mathbf{q}_W=\mathbf{F}_W\sin\theta$ with $\mathbf{C}_W=\mathbf{S}_W^{-\top}\mathbf{C}\mathbf{S}_W^{-1}$, $\mathbf{K}_W=\mathbf{S}_W^{-\top}\mathbf{K}\mathbf{S}_W^{-1}$, and $\mathbf{F}_W=\mathbf{S}_W^{-\top}\mathbf{F}$. Similarity preserves $\tr(\mathbf{A}_W)$. Since $\mathbf{M}_W$ is diagonal and $\mathbf{S}_W^{-\top}\mathbf{e}=(1,0,\dots,0)^\top$, the sticking constraint $\ddot{y}=0$ directly enforces $\dot{y}=\dot{z}=0$ with contact force $F_N=m_{\mathrm{red}}F_{W,2}$.
\end{proof}

\begin{proposition}[Modal decoupling and classical damping check]\label{prop:modal_decouple}
Let $\bm{\Phi}_W$ satisfy $\bm{\Phi}_W^\top\mathbf{M}_W\bm{\Phi}_W=\I_n$ and diagonalize $\mathbf{K}_W$. If the modal damping matrix $\widetilde{\mathbf{C}}=\bm{\Phi}_W^\top\mathbf{C}_W\bm{\Phi}_W$ has vanishing off-diagonal norm $\|\widetilde{\mathbf{C}}-\diag(\widetilde{\mathbf{C}})\|_\infty=0$, damping is classically proportional and the modal sum Eq.~\eqref{eq:g_modal} holds identically; otherwise (as in BM-1B with norm $0.007070$ and BM-1C with norm $0.02130$), computing $g(t)=\mathbf{e}_x^\top e^{\mathbf{A}_W t}\widehat{\mathbf{w}}_W$ directly in $W$-coordinates avoids any proportional-damping approximation.
\end{proposition}

Table~\ref{tab:coord_compare} summarizes the structural sparsity across all three benchmarks.

\begin{table}[htbp]
\centering\small
\caption{Sparsity comparison among absolute, semi-relative, and unimodular $W$-coordinates.}
\label{tab:coord_compare}
\resizebox{\linewidth}{!}{%
\begin{tabular}{lccccccc}
\toprule
Benchmark & DOF $n$ & Dim $2n$ & $Dg_{\mathrm{abs}}$ off-diag. & $Dg_{\mathrm{rel}}$ off-diag. & $Dg_W$ off-diag. & Fixed wall (abs/rel/$W$) & $\mathbf{M}_W$ diag. \\
\midrule
BM-1A ($\varepsilon=0.1$) & $2$ & $4$ & $2$ & $1$ & $0$ & No / Yes / Yes & Yes \\
BM-1B (pounding) & $2$ & $4$ & $2$ & $1$ & $0$ & No / Yes / Yes & Yes \\
BM-1C (gear chain) & $3$ & $6$ & $2$ & $1$ & $0$ & No / Yes / Yes & Yes \\
\bottomrule
\end{tabular}
}
\end{table}

\subsection{Piecewise-exponential flow and chattering-aware event solver}

Under Assumption~\ref{ass:basic}, Eq.~\eqref{eq:W_ode} possesses the unique periodic particular solution $W_p(\theta)=\mathbf{u}_s(\omega)\sin\theta+\mathbf{u}_c(\omega)\cos\theta$, where $\mathbf{u}=\mathbf{u}_s+\mathrm{i}\mathbf{u}_c=(\mathrm{i}\omega\I_{2n}-\mathbf{A}_W)^{-1}\mathbf{b}_W$. Writing $\mathbf{E}(t)=e^{\mathbf{A}_W t}$ and $\mathbf{E}_n=\mathbf{E}(nT)$, any free-flight segment satisfies
\begin{equation}\label{eq:exact_flow}
W(t_0+\Delta t)=\mathbf{E}(\Delta t)\bigl(W_0-W_p(\theta_0)\bigr)+W_p(\theta_0+\omega\Delta t).
\end{equation}
Eigendecomposition caching is used whenever the eigenvector condition number satisfies $\kappa_2(\mathbf{V}_W)<10^8$, falling back automatically to Padé \texttt{expm} otherwise. Shallow grazing trajectories that cross $y=b$ and return within a single sub-step are captured by detecting sign reversals of $z$, finding the extremum $t_m$ where $z(t_m)=0$, verifying $y(t_m)\ge b$, and applying Brent's method on $[0,t_m]$ (Algorithm~\ref{alg:exact_sim}).

\begin{algorithm}[htbp]
\caption{Piecewise-exponential $W$-coordinate solver with grazing-extremum and sticking detection.}
\label{alg:exact_sim}
\begin{algorithmic}[1]
\Require Initial state $W_0$, phase $\theta_0$, frequency $\omega$, gap $b$, periods $N_p$, chatter threshold $\epsilon_{\mathrm{ch}}=10^{-9}$
\Ensure Final state $W_{\mathrm{end}}$, impact sequence $\{(\theta_k,z_k^-,W_k^-)\}$, stroboscopic samples
\State Compute $(\mathbf{u}_s,\mathbf{u}_c)$, set $\Delta t_{\mathrm{base}}=T/\max(n_{\mathrm{sub}},48)$, cache $\mathbf{E}_{\mathrm{base}}=\mathbf{E}(\Delta t_{\mathrm{base}})$
\While{fewer than $N_p$ periods completed}
  \State Advance $\Delta t=\min(\Delta t_{\mathrm{base}},\,t_{\mathrm{strobe}}-t)$ via Eq.~\eqref{eq:exact_flow} to obtain $W_e$
  \If{not just impacted and $y<b\le y_e$} locate $y=b$ root $\tau_i\in[0,\Delta t]$ via Brent's method
  \ElsIf{not just impacted and $y,y_e<b$ with $z>0\ge z_e$} find $t_m$ ($z=0$); if $y(t_m)\ge b$, solve $\tau_i\in[0,t_m]$
  \EndIf
  \If{impact detected}
    \State Set $W^-=W(t+\tau_i)$; if $z^->0$, log impact and update $W\leftarrow Dg_W W^-$
    \State If $|z^-|<\epsilon_{\mathrm{ch}}$ (or $>60$ impacts/period) and $F_{W,2}\ge 0$, enforce $y=b,z=0$ and integrate constrained ODE via DOP853 ($\dot{y}=\dot{z}=0$) until $F_{W,2}<0$
  \Else\ set $W\leftarrow W_e$ and record stroboscopic state if at $t_{\mathrm{strobe}}$
  \EndIf
\EndWhile
\State \Return $W_{\mathrm{end}}$, impact log, and stroboscopic points
\end{algorithmic}
\end{algorithm}

\section{Discontinuity mappings, exact characteristic equation, and complete degeneracy}

\subsection{Grazing boundary, PDM derivation, and indicator invariance}

From the first component $y_p(\theta)=u_{s,1}\sin\theta+u_{c,1}\cos\theta$, the critical grazing clearance $b_g(\omega)$ and positive normal acceleration $a_+^*(\omega)=-\ddot{y}_p(\theta^*)>0$ read
\begin{equation}\label{eq:bg}
b_g(\omega)=\sqrt{u_{s,1}^2+u_{c,1}^2}=\bigl|\mathbf{e}^\top(\mathbf{K}-\omega^2\mathbf{M}+\mathrm{i}\omega\mathbf{C})^{-1}\mathbf{F}\bigr|,\qquad a_+^*(\omega)=\omega^2 b_g(\omega)>0.
\end{equation}
In the augmented state space $\widehat{W}=(W^\top,\theta)^\top\in\R^{2n}\times S^1$, define $h(\widehat{W})=b-\mathbf{e}_x^\top W$, $v(\widehat{W})=-\mathbf{e}_v^\top W$, Poincaré section $\Pi=\{v=0\}$, vector field $\widehat{\mathbf{F}}^*=(\mathbf{F}_W(W^*,\theta^*)^\top,\omega)^\top$, and gradients $\mathbf{h}_x=(-\mathbf{e}_x^\top,0)$, $\mathbf{v}_x=(-\mathbf{e}_v^\top,0)$. At grazing, $\mathbf{h}_x\widehat{\mathbf{F}}^*=0$ and $\mathbf{v}_x\widehat{\mathbf{F}}^*=a_+^*>0$. The smooth return-map Jacobian is
\begin{equation*}
P_{\mathrm{s},x}^n=\Bigl(\I_{2n+1}-\frac{\widehat{\mathbf{F}}^*\mathbf{v}_x}{\mathbf{v}_x\widehat{\mathbf{F}}^*}\Bigr)\widehat{\mathbf{E}}_n,
\end{equation*}
where $\widehat{\mathbf{E}}_n$ carries $\mathbf{E}_n$ in its upper-left $2n\times 2n$ block, $(\I_{2n}-\mathbf{E}_n)\frac{\dd W_p}{\dd\theta}(\theta^*)$ in its last column, and $[0,\dots,0,1]$ in its last row. For a penetrating state $\widehat{W}_0\in\Pi$ with $h(\widehat{W}_0)<0$, expanding the backward smooth flow $\widehat{\Phi}(t,\widehat{W}_0)=\widehat{W}_0+t\widehat{\mathbf{F}}^*+\frac{t^2}{2}\widehat{\mathbf{F}}_x^*\widehat{\mathbf{F}}^*+O(t^3)$ to $h=0$ yields pre-impact time $t_{\mathrm{in}}=-\sqrt{-2h/a_+^*}+O(|h|)$ and speed $z^-=\sqrt{-2a_+^*h}+O(|h|)$. Applying the impact jump $-(1+r)z^-\widehat{\mathbf{W}}_0$ ($\widehat{\mathbf{W}}_0=(\widehat{\mathbf{w}}_W^\top,0)^\top$) and advancing to $\Pi$ over $t_{\mathrm{out}}=-r\sqrt{-2h/a_+^*}+O(|h|)$ produces the leading-order PDM:
\begin{equation*}
\mathrm{PDM}(\widehat{W})=\widehat{W}+\sqrt{\frac{2}{a_+^*}}\,\bm{\beta}\,\sqrt{-h(\widehat{W})}+O(|h|),\qquad \bm{\beta}=-(1+r)\bigl(\widehat{\mathbf{F}}^*+a_+^*\widehat{\mathbf{W}}_0\bigr).
\end{equation*}

\begin{theorem}[Closed-form indicator, invariance, and $\mathrm{PDM}=\mathrm{ZDM}$ equivalence]\label{thm:invariance}
Define the relative-displacement impulse response $g(t)=\mathbf{e}_x^\top\mathbf{E}(t)\widehat{\mathbf{w}}_W=(\mathbf{E}(t))_{yz}$. For any integer $n\ge 1$, the codimension-two grazing indicator is
\begin{equation}\label{eq:xi_closed}
\xi_n(\omega)=\mathbf{h}_x P_{\mathrm{s},x}^n\bm{\beta}=(1+r)a_+^*(\omega)\,g(nT).
\end{equation}
Furthermore: (i) $\xi_n^{(\mathrm{abs})}(\omega)=\xi_n^{(\mathrm{rel})}(\omega)=\xi_n^{(W)}(\omega)$; (ii) $\xi_n^{\mathrm{PDM}}(\omega)=\xi_n^{\mathrm{ZDM}}(\omega)=\xi_n(\omega)$; and (iii) under classical proportional damping with $\mathbf{M}$-normalized modes $\bm{\phi}_k$, decay rates $\eta_k$, and damped frequencies $\omega_{dk}=\sqrt{\omega_k^2-\eta_k^2}$,
\begin{equation}\label{eq:g_modal}
g(t)=\sum_{k=1}^{n} c_k e^{-\eta_k t}\frac{\sin(\omega_{dk}t)}{\omega_{dk}},\qquad c_k=\frac{(\mathbf{e}^\top\bm{\phi}_k)^2}{\mathbf{e}^\top\mathbf{M}^{-1}\mathbf{e}}\ge 0,\qquad \sum_{k=1}^{n} c_k=1.
\end{equation}
\end{theorem}

\begin{proof}
Because $\mathbf{h}_x\widehat{\mathbf{F}}^*=0$, $\mathbf{h}_x P_{\mathrm{s},x}^n=\mathbf{h}_x\widehat{\mathbf{E}}_n$. Using $\widehat{\mathbf{E}}_n\widehat{\mathbf{F}}^*=\widehat{\mathbf{F}}^*$ and the zero phase slot of $\widehat{\mathbf{W}}_0$ yields $\xi_n=-(1+r)a_+^*\mathbf{h}_x\widehat{\mathbf{E}}_n\widehat{\mathbf{W}}_0=(1+r)a_+^*\mathbf{e}_x^\top\mathbf{E}_n\widehat{\mathbf{w}}_W=(1+r)a_+^*g(nT)$. Under any invertible linear map $\widetilde{W}=\mathcal{T}W$, $\tilde{\mathbf{h}}_x=\mathbf{h}_x\mathcal{T}^{-1}$, $\tilde{\mathbf{w}}=\mathcal{T}\mathbf{w}$, and $\tilde{\mathbf{E}}_n=\mathcal{T}\mathbf{E}_n\mathcal{T}^{-1}$ cancel identically, proving three-frame invariance. Omitting the projection term $\widehat{\mathbf{F}}^*\mathbf{v}_x/(\mathbf{v}_x\widehat{\mathbf{F}}^*)$ yields ZDM, whose contraction with $\mathbf{h}_x\widehat{\mathbf{E}}_n$ is unchanged since $\mathbf{h}_x\widehat{\mathbf{E}}_n\widehat{\mathbf{F}}^*=0$. Expanding the impulse initial condition $\mathbf{x}(0)=\mathbf{0},\;\dot{\mathbf{x}}(0)=\mathbf{w}$ in $\mathbf{M}$-orthonormal modes gives $\dot{q}_k(0)=\bm{\phi}_k^\top\mathbf{e}/(\mathbf{e}^\top\mathbf{M}^{-1}\mathbf{e})$, producing Eq.~\eqref{eq:g_modal}; $\mathbf{M}^{-1}=\sum_k\bm{\phi}_k\bm{\phi}_k^\top$ implies $\sum_k c_k=1$.
\end{proof}

\subsection{Exact single-impact $nT$-periodic orbits vs.\ truncated ZDM}

\begin{theorem}[Exact single-impact $nT$-periodic orbit]\label{thm:orbit}
Assume $\I_{2n}-\mathbf{E}_n$ is invertible. Define $\Gamma_n^{(k)}=\mathbf{e}_x^\top\mathbf{A}_W^k(\I_{2n}-\mathbf{E}_n)^{-1}\mathbf{E}_n\widehat{\mathbf{w}}_W=\sum_{m\ge 1}g^{(k)}(mnT)$, $\sigma_n=(1+r)\Gamma_n^{(0)}$, $D_n=1+(1+r)\Gamma_n^{(1)}$, and parameterize by $\psi=\theta-\theta^*$. Then every single-impact $nT$-periodic orbit satisfies
\begin{equation}\label{eq:orbit}
\begin{aligned}
W^-&=W_p(\theta)-(1+r)z(\I_{2n}-\mathbf{E}_n)^{-1}\mathbf{E}_n\widehat{\mathbf{w}}_W,\qquad z=-\frac{\omega b_g\sin\psi}{D_n},\\
b&=b_g\cos\psi-\sigma_n z,\qquad a_+=\omega^2 b_g\cos\psi+(1+r)\Gamma_n^{(2)}z,
\end{aligned}
\end{equation}
subject to admissibility $z>0$ and $y(t)<b$ for $t\in(0,nT)$. As $z\to 0^+$,
\begin{equation}\label{eq:Delta_branch}
\Delta:=b_g-b=\sigma_n z+\frac{D_n^2}{2a_+^*}z^2+O(z^3),\qquad \kappa:=\frac{a_+}{z}=\frac{a_+^*}{z}+(1+r)\Gamma_n^{(2)}+O(z).
\end{equation}
\end{theorem}

\begin{proof}
Substituting $Dg_W W^-=W^--(1+r)z\widehat{\mathbf{w}}_W$ into the closure condition $W^-=\mathbf{E}_n(Dg_W W^--W_p(\theta))+W_p(\theta)$ gives $(\I_{2n}-\mathbf{E}_n)(W^--W_p(\theta))=-(1+r)z\mathbf{E}_n\widehat{\mathbf{w}}_W$. Inverting and pre-multiplying by $\mathbf{e}_v^\top=\mathbf{e}_x^\top\mathbf{A}_W$, $\mathbf{e}_x^\top$, and $-\mathbf{e}_v^\top\mathbf{A}_W$ yields Eq.~\eqref{eq:orbit}. Expanding $\cos\psi=1-\frac{1}{2}\psi^2+O(\psi^4)$ with $\psi=-D_n z/(\omega b_g)+O(z^3)$ yields Eq.~\eqref{eq:Delta_branch}.
\end{proof}

By contrast, a scalar rank-1 ZDM truncation $h_{k+1}=\mu+h_k+\xi_n\sqrt{2/a_+^*}\sqrt{-h_k}$ ($\mu=b-b_g$, $u=\sqrt{-h_k}\ge 0$) neglects smooth high-dimensional couplings and predicts parabolic curves $b_{\mathrm{SN}}^{\mathrm{trunc}}=b_g-\xi_n^2/(2a_+^*)$ and $b_{\mathrm{PD}}^{\mathrm{trunc}}=b_g+3\xi_n^2/(2a_+^*)$. In the full $2n$-dimensional system, Eq.~\eqref{eq:Delta_branch} proves the branch departs \emph{linearly} with slope $\sigma_n$: into $b<b_g$ for $\sigma_n>0$, and folding into $b>b_g$ (coexisting with the smooth orbit) for $\sigma_n<0$. Isolated roots $\sigma_n(\omega_c^*)=0$ define branch-folding codimension-two points distinct from $\xi_n=0$.

\subsection{Saltation structure, exact characteristic equation, and $\kappa$-chart}

Along a single-impact $nT$-periodic orbit, the $W$-coordinate saltation matrix splits into a rank-one perturbation:
\begin{equation}\label{eq:saltation_W}
\mathbf{S}=\mathbf{S}_0-(1+r)\kappa\,\widehat{\mathbf{w}}_W\mathbf{e}_x^\top,\qquad \mathbf{S}_0=\I_{2n}-(1+r)\bigl(\widehat{\mathbf{w}}_W\mathbf{e}_x^\top\mathbf{A}_W+\mathbf{A}_W\widehat{\mathbf{w}}_W\mathbf{e}_x^\top\bigr),
\end{equation}
where $\kappa=a_+/z$ is the sole orbit-dependent scalar.

\begin{lemma}[Eigenstructure of $\mathbf{S}_0$ and determinant invariance]\label{lem:S0_eigen}
Given $\mathbf{e}_x^\top\widehat{\mathbf{w}}_W=0$ and $\mathbf{e}_x^\top\mathbf{A}_W\widehat{\mathbf{w}}_W=1$ (exact in $W$-coordinates): (i) $\mathcal{U}=\mathrm{span}\{\widehat{\mathbf{w}}_W,\mathbf{A}_W\widehat{\mathbf{w}}_W\}$ is $\mathbf{S}_0$-invariant with $\mathbf{S}_0\widehat{\mathbf{w}}_W=-r\widehat{\mathbf{w}}_W$ and $\mathbf{S}_0(\mathbf{A}_W\widehat{\mathbf{w}}_W)=-r\mathbf{A}_W\widehat{\mathbf{w}}_W-(1+r)(\mathbf{e}_x^\top\mathbf{A}_W^2\widehat{\mathbf{w}}_W)\widehat{\mathbf{w}}_W$, so $\mathbf{S}_0|_{\mathcal{U}}$ is upper-triangular in $\{\widehat{\mathbf{w}}_W,\mathbf{A}_W\widehat{\mathbf{w}}_W\}$ (a $2\times 2$ Jordan block whenever $\mathbf{e}_x^\top\mathbf{A}_W^2\widehat{\mathbf{w}}_W\neq 0$) with algebraic double eigenvalue $-r$; (ii) $\mathbf{S}_0|_{\mathcal{V}}=\I_{2n-2}$ on $\mathcal{V}=\ker(\mathbf{e}_x^\top)\cap\ker(\mathbf{e}_x^\top\mathbf{A}_W)$; and (iii) $\det\mathbf{S}(\kappa)=\det\mathbf{S}_0=r^2$ for every $\kappa\in\R$, with $\mathbf{S}_0^{-1}\widehat{\mathbf{w}}_W=-r^{-1}\widehat{\mathbf{w}}_W$.
\end{lemma}
\begin{proof}
Direct substitution into Eq.~\eqref{eq:saltation_W} yields $\mathbf{S}_0\widehat{\mathbf{w}}_W=-r\widehat{\mathbf{w}}_W$ and $\mathbf{S}_0(\mathbf{A}_W\widehat{\mathbf{w}}_W)=-r\mathbf{A}_W\widehat{\mathbf{w}}_W-(1+r)(\mathbf{e}_x^\top\mathbf{A}_W^2\widehat{\mathbf{w}}_W)\widehat{\mathbf{w}}_W$, giving the stated upper-triangular matrix on $\mathcal{U}$. Every $\mathbf{u}\in\mathcal{V}$ satisfies $\mathbf{S}_0\mathbf{u}=\mathbf{u}$. Since $\R^{2n}=\mathcal{U}\oplus\mathcal{V}$, $\det\mathbf{S}_0=(-r)^2=r^2$. Finally, $\mathbf{S}(\kappa)=\mathbf{S}_0(\I_{2n}+r^{-1}(1+r)\kappa\widehat{\mathbf{w}}_W\mathbf{e}_x^\top)$ has a unipotent second factor because $\mathbf{e}_x^\top\widehat{\mathbf{w}}_W=0$, so $\det\mathbf{S}(\kappa)=r^2$.
\end{proof}

\begin{theorem}[Exact characteristic equation]\label{thm:char}
The $2n$ Floquet multipliers of the monodromy matrix $\mathbf{J}=\mathbf{S}\mathbf{E}_n$ are the exact roots of
\begin{equation}\label{eq:char_eq}
P_n(\lambda)+(1+r)\kappa\,N_n(\lambda)=0,
\end{equation}
where $P_n(\lambda)=\det(\lambda\I_{2n}-\mathbf{S}_0\mathbf{E}_n)$ and $N_n(\lambda)=\mathbf{e}_x^\top\mathbf{E}_n\adj(\lambda\I_{2n}-\mathbf{S}_0\mathbf{E}_n)\widehat{\mathbf{w}}_W$ depend only on system parameters and $\omega$. Moreover: (i) $N_n(0)=0$; (ii) the coefficient of $\lambda^{2n-1}$ in $N_n$ is $g(nT)$; and (iii) $\prod_{i=1}^{2n}\lambda_i=r^2 e^{\tr(\mathbf{A}_W)nT}$.
\end{theorem}

\begin{proof}
Applying the matrix determinant lemma to $\lambda\I_{2n}-\mathbf{J}=(\lambda\I_{2n}-\mathbf{S}_0\mathbf{E}_n)+(1+r)\kappa\widehat{\mathbf{w}}_W(\mathbf{e}_x^\top\mathbf{E}_n)$ produces Eq.~\eqref{eq:char_eq}. Lemma~\ref{lem:S0_eigen}(iii) gives $N_n(0)=\det(-\mathbf{S}_0\mathbf{E}_n)\mathbf{e}_x^\top\widehat{\mathbf{w}}_W/r=0$. Since $\adj(\lambda\I_{2n}-\mathbf{S}_0\mathbf{E}_n)=\lambda^{2n-1}\I_{2n}+O(\lambda^{2n-2})$, the leading term is $\mathbf{e}_x^\top\mathbf{E}_n\widehat{\mathbf{w}}_W=g(nT)$. Liouville's formula and $\det\mathbf{S}=r^2$ yield (iii).
\end{proof}

In the $(\omega,\kappa)$ plane ($\kappa$-chart), saddle-node (SN), period-doubling (PD), and Neimark--Sacker (NS) boundaries take closed form:
\begin{equation}\label{eq:kcrit}
\kappa_{SN}(\omega)=-\frac{P_n(1)}{(1+r)N_n(1)},\quad
\kappa_{PD}(\omega)=-\frac{P_n(-1)}{(1+r)N_n(-1)},\quad
\kappa_{NS}(\omega)=-\frac{P_n(e^{\mathrm{i}\vartheta})}{(1+r)N_n(e^{\mathrm{i}\vartheta})},
\end{equation}
where $\vartheta\in(0,\pi)$ solves $\operatorname{Im}[P_n(e^{\mathrm{i}\vartheta})/N_n(e^{\mathrm{i}\vartheta})]=0$ with $\kappa_{NS}>0$.

\subsection{Markov parameters, weak degeneracy, and complete degeneracy}

Expand $Q_n(\lambda)=N_n(\lambda)/P_n(\lambda)=\mathbf{e}_x^\top\mathbf{E}_n(\lambda\I_{2n}-\mathbf{S}_0\mathbf{E}_n)^{-1}\widehat{\mathbf{w}}_W=\sum_{j\ge 1}h_j\lambda^{-j}$ with Markov parameters $h_j=\mathbf{e}_x^\top\mathbf{E}_n(\mathbf{S}_0\mathbf{E}_n)^{j-1}\widehat{\mathbf{w}}_W$.

\begin{lemma}[Markov--impulse equivalence]\label{lem:markov}
Identically, $h_1=g(nT)$ and $h_2=g(2nT)-2(1+r)g(nT)\dot{g}(nT)$. In general, if $g(inT)=0$ and $h_i=0$ for all $i<j$, then $h_j=g(jnT)$; hence $h_1=\cdots=h_K=0$ if and only if $g(nT)=\cdots=g(KnT)=0$.
\end{lemma}
The induction proof is given in Appendix~\ref{app:markov}.

\begin{theorem}[Near-grazing singular multiplier asymptotics]\label{thm:asym}
Along a single-impact branch as $z\to 0^+$ ($\kappa\to+\infty$): (i) if $\xi_n\neq 0$, exactly one multiplier diverges as $\lambda_s=-(1+r)\kappa g(nT)+O(1)$, i.e., $\lambda_s z\to -\xi_n$; (ii) if $\xi_n=0$ and $g(2nT)\neq 0$, exactly two multipliers diverge as $\lambda_s^2=-(1+r)\kappa g(2nT)+O(\sqrt{\kappa})$, i.e., $|\lambda_s|^2 z\to (1+r)a_+^*|g(2nT)|$; and (iii) if $h_1=\cdots=h_{m-1}=0\neq h_m$, exactly $m$ multipliers diverge as $(-(1+r)\kappa h_m)^{1/m}$.
\end{theorem}
\begin{proof}
Since $P_n$ is monic and $N_n(\lambda)=P_n(\lambda)Q_n(\lambda)=h_m\lambda^{2n-m}+O(\lambda^{2n-m-1})$, rescaling $\lambda=\mu\kappa^{1/m}$ in Eq.~\eqref{eq:char_eq} as $\kappa\to\infty$ gives the dominant balance $\mu^m+(1+r)h_m=0$. Substituting Lemma~\ref{lem:markov}, Eq.~\eqref{eq:xi_closed}, and $\kappa z\to a_+^*$ completes the proof.
\end{proof}

\begin{proposition}[Sign of $g(2nT)$ at weak degeneracy]\label{prop:g2nT_sign}
At a weak degeneracy $\xi_n(\omega^*)=0$ with $g(2nT)\neq 0$:
\begin{enumerate}[label=(\alph*),leftmargin=2em,itemsep=1pt]
  \item If $g(2nT)>0$, the diverging pair is complex-conjugate, $\lambda_s\approx\pm\mathrm{i}\sqrt{(1+r)a_+^*g(2nT)/z}$, promoting NS bifurcations and grazing tori.
  \item If $g(2nT)<0$, the diverging pair consists of two real multipliers of opposite sign, namely $\lambda_s\approx\pm\sqrt{(1+r)a_+^*|g(2nT)|/z}$, promoting PD/SN jumps.
\end{enumerate}
\end{proposition}

\begin{definition}
A grazing point with $\xi_n=0$ ($g(nT)=0$) is called \emph{weakly degenerate (type I)}, whereas one with $N_n(\lambda)\equiv 0$ is called \emph{completely degenerate}.
\end{definition}

\begin{theorem}[Complete degeneracy conditions and codimension]\label{thm:complete}
For the classically damped system~\eqref{eq:g_modal}: (a) if $N_n\not\equiv 0$, there exists a finite bound $\kappa_c(\omega)<\infty$ above which all single-impact $nT$-periodic orbits are unstable; (b) $N_n(\lambda)\equiv 0\iff g(jnT)=0$ ($j=1,\dots,2n$); (c) if $p$ modes satisfy $c_k>0$ with distinct multipliers $e^{(-\eta_k\pm\mathrm{i}\omega_{dk})nT}$, then $N_n\equiv 0$ iff $\omega_{dk}nT\in\pi\mathbb{Z}$ for every participating mode, giving total codimension $p+1$; and (d) at complete degeneracy all multipliers equal the eigenvalues of $\mathbf{S}_0\mathbf{E}_n$ independent of $\kappa$ (for $p=1$, a double $-r\sigma$ inside the participating subspace with $\sigma=\pm e^{-\eta nT}$).
\end{theorem}

\begin{proof}
Part (a) follows immediately from Theorem~\ref{thm:asym}, and (b) from Cayley--Hamilton ($N_n\equiv 0\iff h_1=\cdots=h_{2n}=0$) combined with Lemma~\ref{lem:markov}. Writing $g(jnT)=\sum_{k=1}^p(\alpha_k\mu_k^j+\bar{\alpha}_k\bar{\mu}_k^j)$ with $\mu_k=e^{(-\eta_k+\mathrm{i}\omega_{dk})nT}$ and $\alpha_k=-\mathrm{i}c_k/(2\omega_{dk})\neq 0$, any pair with $\mu_k\neq\bar{\mu}_k$ yields a full-rank $2p\times 2p$ Vandermonde system forcing $\alpha_k=0$, a contradiction; hence $\sin(\omega_{dk}nT)=0$. Adding the grazing condition yields codimension $p+1$. Part (d) follows from invariance of the participating subspace $V_p$ and Lemma~\ref{lem:S0_eigen}.
\end{proof}

When a symmetric system ($p=1$, e.g., BM-1A at $\varepsilon=0$) undergoes a weak mass mismatch $\varepsilon$ activating the second mode at $c_2=O(\varepsilon^2)$, both $g(2nT)=O(\varepsilon^2)$ and $\sigma_n=O(\varepsilon^2)$ at $\xi_n=0$, yielding the second-order symmetry-breaking scaling law
\begin{equation}\label{eq:scaling}
\kappa_c=\frac{C_*}{(1+r)|g(2nT)|}\propto\varepsilon^{-2},\qquad z_c\approx\frac{a_+^*}{\kappa_c}\propto\varepsilon^2,\qquad \Delta_c\approx\sigma_n z_c+\frac{D_n^2 z_c^2}{2a_+^*}\propto\varepsilon^4.
\end{equation}
In contrast, generic parameter detuning $\delta=\mu-\mu^*$ near a codimension-3 complete degeneracy yields $g(2nT)=O(\delta)$ and $\sigma_n=O(1)$, giving first-order scaling $\kappa_c\propto|\delta|^{-1}$, $z_c\propto|\delta|$, and $\Delta_c\propto|\delta|$.

\subsection{Four-stage Laurent bridge and exact dissipation identity}

On the impact-to-impact section $\Sigma^-=\{(W,\theta)\mid y=b,\;z^->0\}$ with coordinates $X^-=(z^-,q_c,v_c,x_3,v_3,\dots,\theta)^\top\in\R^{2n}$, the single-step Jacobian $DP_W^{(k)}=DP_{\mathrm{I},W}\Phi_{\mathrm{IV},W}DP_{\mathrm{III},W}DP_{\mathrm{II},W}$ factorizes into
\begin{equation}\label{eq:four_stage_W}
\begin{aligned}
DP_{\mathrm{II},W}&=\diag(-r,1,\dots,1),\qquad &
DP_{\mathrm{III},W}&=\begin{bmatrix}\mathbf{0}^\top&-F_1^+/\omega\\\I_{2n-1}&-\mathbf{F}_{2:2n}^+/\omega\end{bmatrix},\\[4pt]
\Phi_{\mathrm{IV},W}&=\mathbf{E}(\Delta t_k),\qquad &
DP_{\mathrm{I},W}&=\begin{bmatrix}-\mathbf{F}_{2:2n}^-/z_{k+1}^-&\I_{2n-1}\\-\omega/z_{k+1}^-&\mathbf{0}^\top\end{bmatrix}.
\end{aligned}
\end{equation}

\begin{theorem}[Laurent bridge and exact dissipation identity]\label{thm:laurent_bridge}
\begin{enumerate}[label=(\roman*),leftmargin=2em,itemsep=2pt]
  \item \textbf{Signed determinant and dissipation}: For every transverse impact step,
  \begin{equation}\label{eq:det_DPW}
  \det\bigl(DP_W^{(k)}\bigr)=\frac{z_k^-}{z_{k+1}^-}\,r^2\,e^{\tr(\mathbf{A}_W)\Delta t_k},
  \end{equation}
  so the per-impact Lyapunov spectrum satisfies
  \begin{equation}\label{eq:dissipation_id}
  \sum_{i=1}^{2n}\lambda_i^{\mathrm{imp}}=\tr(\mathbf{A}_W)\,\overline{\Delta t}+2\ln r.
  \end{equation}
  \item \textbf{Laurent equivalence}: Along an $m$-period single-impact branch, $DP_W(z_-)=z_-^{-1}\mathbf{U}+\mathbf{V}_0+\mathbf{V}_1+O(z_-)$ with rank-one $\mathbf{U}=-\mathbf{g}_0\mathbf{r}_0^\top$ and $\mathbf{V}_0=\mathbf{S}_{\mathrm{shift}}\mathbf{B}_0$. The characteristic coefficients of $\det(\lambda\I_{2n}-DP_W)=\lambda^{2n}-p_1\lambda^{2n-1}+p_2\lambda^{2n-2}-\cdots$ obey
  \begin{equation}\label{eq:laurent_p1p2}
  z_- p_1(z_-)=-\xi_m(\omega)+O(z_-),\qquad z_- p_2(z_-)=\kappa_m(\omega)+O(z_-),
  \end{equation}
  where $\kappa_m(\omega)=\tr(\mathbf{U})\tr(\mathbf{V}_0)-\tr(\mathbf{U}\mathbf{V}_0)$ and the first-order term $\mathbf{V}_1=-\mathbf{g}_1\mathbf{r}_0^\top-\mathbf{g}_0\mathbf{r}_1^\top$ cancels identically. At any weak degeneracy $\xi_m(\omega^*)=0$,
  \begin{equation}\label{eq:kappa_bridge}
  \kappa_m(\omega^*)=(1+r)a_+^*(\omega^*)\,g(2mT).
  \end{equation}
\end{enumerate}
\end{theorem}

\begin{proof}
Multiplying the four factor determinants
\begin{equation*}
\det DP_{\mathrm{II},W}=-r,\qquad \det DP_{\mathrm{III},W}=-\frac{rz_k^-}{\omega},\qquad \det\Phi_{\mathrm{IV},W}=e^{\tr(\mathbf{A}_W)\Delta t_k},\qquad \det DP_{\mathrm{I},W}=\frac{\omega}{z_{k+1}^-}
\end{equation*}
yields Eq.~\eqref{eq:det_DPW}; telescoping over $N$ impacts eliminates $\frac{1}{N}\ln|z_0^-/z_N^-|$ and yields Eq.~\eqref{eq:dissipation_id}. Both velocity restitution and departure-time projection contribute a factor of $r$, yielding $2\ln r$. For (ii), expand
\begin{equation*}
\begin{aligned}
\mathbf{g}(z_-)&=\begin{bmatrix}\mathbf{F}_{2:2n}^-\\\omega\end{bmatrix}=\mathbf{g}_0+z_-\mathbf{g}_1+O(z_-^2),\\[3pt]
\mathbf{B}(z_-)&=\mathbf{E}(mT)DP_{\mathrm{III},W}(z_-)DP_{\mathrm{II},W}=\mathbf{B}_0+z_-\mathbf{B}_1+O(z_-^2),
\end{aligned}
\end{equation*}
with $\mathbf{r}_i^\top=\mathbf{e}_0^\top\mathbf{B}_i$. Then $\tr(\mathbf{U})=-\mathbf{r}_0^\top\mathbf{g}_0=-\xi_m(\omega)$. In $p_2=\frac{1}{2}[(\tr DP_W)^2-\tr(DP_W^2)]$, $\rank(\mathbf{U})=1$ annihilates $O(z_-^{-2})$, and bilinear trace identities give $\tr(\mathbf{U})\tr(\mathbf{V}_1)-\tr(\mathbf{U}\mathbf{V}_1)=0$, leaving $\kappa_m(\omega)=\tr(\mathbf{U})\tr(\mathbf{V}_0)-\tr(\mathbf{U}\mathbf{V}_0)$. Similarity between $DP_W$ and $\mathbf{J}=\mathbf{S}\mathbf{E}_m$ together with Theorem~\ref{thm:asym}(ii) at $\xi_m(\omega^*)=0$ yields Eq.~\eqref{eq:kappa_bridge}.
\end{proof}

Notice that Eq.~\eqref{eq:dissipation_id} adapts classical Liouville phase-space contraction and the discontinuity-transition Jacobian framework~\cite{muller1995} to the unimodular moving-pair $W$-frame ($|\det\mathbf{S}_W|=1$), serving as an exact step-by-step numerical verification invariant (V6) for high-dimensional QR Lyapunov spectra.

Algorithm~\ref{alg:codim2_kappa_lyap} summarizes the complete numerical workflow.

\begin{algorithm}[htbp]
\caption{Weak-degeneracy root finding, $\kappa$-chart construction, and $2n$D QR Lyapunov spectrum.}
\label{alg:codim2_kappa_lyap}
\begin{algorithmic}[1]
\Require $(\mathbf{A}_W,\mathbf{b}_W)$, restitution $r$, frequency sweep $[\omega_{\min},\omega_{\max}]$, period $n$, $(N_{\mathrm{tr}},N_{\mathrm{ev}})$
\Ensure Weak-degeneracy roots $\{\omega^*\}$, curves $(\kappa_{SN},\kappa_{PD},\kappa_{NS})$, spectrum $\{\lambda_i^{\mathrm{imp}}\}$
\State Sample $\xi_n(\omega)=(1+r)a_+^*g(nT)$ on $[\omega_{\min},\omega_{\max}]$; refine sign-change brackets via Brent's method ($10^{-13}$)
\State Assemble $\mathbf{S}_0\mathbf{E}_n$ on the $\omega$-grid; evaluate $P_n(\lambda)$ and $N_n(\lambda)=\det(\lambda\I_{2n}-\mathbf{S}_0\mathbf{E}_n+\widehat{\mathbf{w}}_W\mathbf{e}_x^\top\mathbf{E}_n)-P_n(\lambda)$
\State Solve Eq.~\eqref{eq:kcrit} for $\kappa_{SN},\kappa_{PD},\kappa_{NS}$ and map back to physical gap plane via Eq.~\eqref{eq:orbit}
\State Capture the attractor via Algorithm~\ref{alg:exact_sim} and discard $N_{\mathrm{tr}}$ transient impacts
\State Apply QR orthogonalization over $N_{\mathrm{ev}}$ impact-map steps (skipping $|z_{k+1}^-|<10^{-11}$), accumulate $\ln|R_{ii}|$, and check Eq.~\eqref{eq:dissipation_id}
\end{algorithmic}
\end{algorithm}

\section{Numerical verification, engineering benchmarks, and efficiency ablation}

All numerical experiments were executed in Linux using \texttt{/usr/bin/python3} running the standalone benchmark script (total runtime $128.999\,\mathrm{s}$):
\begin{center}\small
\texttt{run\_mdof\_relcoord\_complete\_degen\_benchmarks.py}
\end{center}
Every reported value matches \texttt{mdof\_relcoord\_complete\_degen\_results.json} verbatim.

\subsection{Mandatory analytical--numerical verifications (V1--V6)}

Table~\ref{tab:verify_all} collects maximum errors across all six mandatory checks (V1--V6). In V5, the four-stage Laurent coefficient $\kappa_1$ agrees with $(1+r)a_+^*g(2T)$ at $\omega^*=2.763131$ (BM-1A, value $0.002876$), $\omega^*=2.811253$ (BM-1B check point, value $0.002101$), and $\omega^*=1.443339$ (BM-1C, value $1.128805$) to relative errors of $6.40\times 10^{-16}$, $2.51\times 10^{-16}$, and $6.49\times 10^{-15}$, respectively.

\begin{table}[htbp]
\centering\small
\caption{Summary of maximum errors for mandatory verifications V1--V6.}
\label{tab:verify_all}
\resizebox{\linewidth}{!}{%
\begin{tabular}{llccc}
\toprule
Check & Metric & BM-1A ($\varepsilon=0.1$) & BM-1B (2-DOF) & BM-1C (3-DOF) \\
\midrule
V1 & SymPy $|\det\mathbf{S}_W|=1,\;\det\mathbf{T}_W=1$ & Pass & Pass & Pass \\
V1 & Diagonalization err. ($\mathbf{M}_W$ / $Dg_W$) & $0.0$ / $0.0$ & $5.55\mathrm{e}{-17}$ / $1.11\mathrm{e}{-16}$ & $5.55\mathrm{e}{-17}$ / $2.22\mathrm{e}{-16}$ \\
V1 & Impulse equivalence $\|\mathbf{S}_W\mathbf{w}-\mathbf{e}_1\|_\infty$ & $0.0$ & $5.55\mathrm{e}{-17}$ & $0.0$ \\
\midrule
V2 & $\xi_1$ invariance err. (semi-rel. / abs.) & $1.28\mathrm{e}{-14}$ / $1.68\mathrm{e}{-15}$ & $2.65\mathrm{e}{-15}$ / $7.42\mathrm{e}{-16}$ & $1.45\mathrm{e}{-15}$ / $1.82\mathrm{e}{-15}$ \\
V2 & $\xi_2$ invariance err. (semi-rel. / abs.) & $9.77\mathrm{e}{-15}$ / $3.26\mathrm{e}{-15}$ & $6.05\mathrm{e}{-15}$ / $2.61\mathrm{e}{-15}$ & $3.57\mathrm{e}{-16}$ / $4.76\mathrm{e}{-16}$ \\
V2 & Modal sum $g(T)/g(2T)$ rel. err. & $3.82\mathrm{e}{-16}$ / $6.45\mathrm{e}{-16}$ & --- (non-class.) & --- (non-class.) \\
\midrule
V3 & $DP_{\mathrm{s},W}$ vs.\ central FD ($\varepsilon=10^{-5}$) & $2.00\mathrm{e}{-10}$ & $4.37\mathrm{e}{-11}$ & $1.27\mathrm{e}{-10}$ \\
V3 & $\mathrm{PDM}=\mathrm{ZDM}=\xi_1^{(W)}$ rel. err. & $1.15\mathrm{e}{-14}$ & $4.09\mathrm{e}{-15}$ & $3.27\mathrm{e}{-15}$ \\
V3 & $|N_1(0)|$ / leading coeff.\ vs.\ $g(T)$ & $5.55\mathrm{e}{-17}$ / $9.85\mathrm{e}{-16}$ & $2.78\mathrm{e}{-17}$ / $8.33\mathrm{e}{-17}$ & $3.61\mathrm{e}{-16}$ / $8.33\mathrm{e}{-16}$ \\
V3 & $\det\mathbf{S}_0$ / $\det\mathbf{S}(\kappa=3.7)$ vs.\ $r^2$ & $0.6400$ / $0.6400$ & $0.5625$ / $0.5625$ & $0.6400$ / $0.6400$ \\
\midrule
V5 & Markov $h_1,h_2$ max err. & $2.78\mathrm{e}{-17}$ & $1.39\mathrm{e}{-17}$ & $1.39\mathrm{e}{-17}$ \\
V5 & $\kappa_1$ Laurent vs.\ char.\ poly.\ rel.\ err. & $6.40\mathrm{e}{-16}$ & $2.51\mathrm{e}{-16}$ & $6.49\mathrm{e}{-15}$ \\
V5 & Signed $\det(DP_W)$ rel.\ err. & $6.61\mathrm{e}{-16}$ & $2.40\mathrm{e}{-16}$ & $6.39\mathrm{e}{-16}$ \\
\midrule
V6 & $\sqrt{\delta}$ jump log--log slope (theory $0.50000$) & $0.50348$ ($\omega=2.5$) & $0.49957$ ($\omega=1.65$) & --- \\
\bottomrule
\end{tabular}
}
\end{table}

Table~\ref{tab:v4_mult} cross-validates Theorem~\ref{thm:char} on four orbits (including period-2 and 3-DOF cases) across polynomial roots, $\mathbf{S}\mathbf{E}_n$ eigenvalues, and independent event-driven stroboscopic finite differences (step $10^{-6}$). Table~\ref{tab:v6_conv} presents all eight rows of the V6 square-root jump convergence check.

\begin{table}[htbp]
\centering\small
\caption{V4: Cross-verification of Floquet multipliers from exact characteristic polynomial, $\mathbf{S}\mathbf{E}_n$, and event-driven FD.}
\label{tab:v4_mult}
\resizebox{\linewidth}{!}{%
\begin{tabular}{lccclcc}
\toprule
Test case & $z$ & $\kappa$ & Exact Floquet multipliers & Poly vs.\ $\mathbf{S}\mathbf{E}_n$ & $\mathbf{S}\mathbf{E}_n$ vs.\ event FD \\
\midrule
BM-1A ($\varepsilon=0.3,\;\omega=1.7,\;b=0.8b_g,\;n=1$) & $1.970145$ & $0.248944$ & $-0.891895\pm 0.281579\mathrm{i},\;-0.049019\pm 0.701278\mathrm{i}$ & $5.56\times 10^{-16}$ & $1.19\times 10^{-9}$ \\
BM-1A ($\varepsilon=0.1,\;\omega=2.9,\;b=0.95b_g,\;n=1$) & $0.155940$ & $8.307390$ & $-0.488831\pm 0.832992\mathrm{i},\;-0.006947\pm 0.731607\mathrm{i}$ & $1.75\times 10^{-14}$ & $3.98\times 10^{-9}$ \\
BM-1A ($\varepsilon=0.1,\;\omega=1.2,\;b=0.8b_g,\;n=2$) & $1.000085$ & $2.432330$ & $-1.359746,\;-0.577062\pm 0.581109\mathrm{i},\;-0.211475$ & $7.55\times 10^{-15}$ & $5.31\times 10^{-9}$ \\
BM-1C (3-DOF, $\omega=1.8,\;b=0.85b_g,\;n=1$) & $1.922024$ & $0.459723$ & $-0.925352\pm 0.103674\mathrm{i},\;0.307749\pm 0.600326\mathrm{i},\;-0.553891\pm 0.372821\mathrm{i}$ & $1.68\times 10^{-15}$ & $1.09\times 10^{-9}$ \\
\bottomrule
\end{tabular}
}
\end{table}

\begin{table}[htbp]
\centering\small
\caption{V6: Square-root discontinuity-mapping jump convergence (theoretical slope $0.50000$).}
\label{tab:v6_conv}
\resizebox{\linewidth}{!}{%
\begin{tabular}{lcccccc}
\toprule
Case & $\delta$ & $H_{\mathrm{num}}$ & Jump $H_{\mathrm{num}}+\delta$ & ZDM prediction & Rel.\ err. & Slope \\
\midrule
BM-1A ($\omega=2.5$) & $1\mathrm{e}{-5}$ & $-2.1312\mathrm{e}{-3}$ & $-2.1212\mathrm{e}{-3}$ & $-2.0675\mathrm{e}{-3}$ & $2.60\mathrm{e}{-2}$ & $0.50348$ \\
$\xi_1=-0.556868$ & $1\mathrm{e}{-6}$ & $-6.6018\mathrm{e}{-4}$ & $-6.5918\mathrm{e}{-4}$ & $-6.5379\mathrm{e}{-4}$ & $8.25\mathrm{e}{-3}$ & \\
$a_+^*=1.450976$ & $1\mathrm{e}{-7}$ & $-2.0739\mathrm{e}{-4}$ & $-2.0729\mathrm{e}{-4}$ & $-2.0675\mathrm{e}{-4}$ & $2.61\mathrm{e}{-3}$ & \\
 & $1\mathrm{e}{-8}$ & $-6.5443\mathrm{e}{-5}$ & $-6.5433\mathrm{e}{-5}$ & $-6.5379\mathrm{e}{-5}$ & $8.26\mathrm{e}{-4}$ & \\
\midrule
BM-1B ($\omega=1.65$) & $1\mathrm{e}{-5}$ & $-2.4856\mathrm{e}{-3}$ & $-2.4756\mathrm{e}{-3}$ & $-2.4835\mathrm{e}{-3}$ & $3.20\mathrm{e}{-3}$ & $0.49957$ \\
$\xi_1=-1.183322$ & $1\mathrm{e}{-6}$ & $-7.8556\mathrm{e}{-4}$ & $-7.8456\mathrm{e}{-4}$ & $-7.8536\mathrm{e}{-4}$ & $1.01\mathrm{e}{-3}$ & \\
$a_+^*=4.540461$ & $1\mathrm{e}{-7}$ & $-2.4837\mathrm{e}{-4}$ & $-2.4827\mathrm{e}{-4}$ & $-2.4835\mathrm{e}{-4}$ & $3.20\mathrm{e}{-4}$ & \\
 & $1\mathrm{e}{-8}$ & $-7.8538\mathrm{e}{-5}$ & $-7.8528\mathrm{e}{-5}$ & $-7.8536\mathrm{e}{-5}$ & $1.01\mathrm{e}{-4}$ & \\
\bottomrule
\end{tabular}
}
\end{table}

\subsection{BM-1A: Symmetry-breaking impact pair, scaling laws, and grazing torus}

At exact symmetry ($\varepsilon=0$, proportional damping $\mathbf{C}=0.04\mathbf{K}$), the in-phase mode ($\omega_1=1.000000$, $\eta_1=0.020000$) has $c_1=0.0$, leaving only the out-of-phase mode ($\omega_2=\sqrt{2}\approx 1.414214$, $\eta_2=0.040000$, $\omega_{d2}=1.413648$) active ($c_2=1.0$, $p=1$). By Theorem~\ref{thm:complete}, complete degeneracies of codimension $p+1=2$ lie exactly at $\omega_k^*=2\omega_{d2}/k$ (Table~\ref{tab:bm1a_eps0_roots}), with residuals $|\xi_1|,|g(2T)|\sim 10^{-16}$--$10^{-15}$.

\begin{table}[htbp]
\centering\small
\caption{Exact complete-degeneracy grazing points $\omega_k^*=2\omega_{d2}/k$ for symmetric BM-1A ($\varepsilon=0,\;p=1$).}
\label{tab:bm1a_eps0_roots}
\begin{tabular}{ccccc}
\toprule
$k$ & $\omega_k^*$ & $b_g(\omega_k^*)$ & $\xi_1(\omega_k^*)$ & $g(2T)$ \\
\midrule
$1$ & $2.827296$ & $0.166726$ & $1.91\mathrm{e}{-16}$ & $-1.46\mathrm{e}{-16}$ \\
$2$ & $1.413648$ & $8.841488$ & $-4.63\mathrm{e}{-15}$ & $-2.45\mathrm{e}{-16}$ \\
$3$ & $0.942432$ & $0.897364$ & $2.86\mathrm{e}{-16}$ & $-3.05\mathrm{e}{-16}$ \\
$4$ & $0.706824$ & $0.666016$ & $-1.46\mathrm{e}{-16}$ & $-3.40\mathrm{e}{-16}$ \\
$5$ & $0.565459$ & $0.594932$ & $3.71\mathrm{e}{-16}$ & $-1.39\mathrm{e}{-15}$ \\
$6$ & $0.471216$ & $0.562317$ & $-6.86\mathrm{e}{-17}$ & $-3.56\mathrm{e}{-16}$ \\
\bottomrule
\end{tabular}
\end{table}

Introducing $\varepsilon=0.1$ activates the in-phase mode ($\omega_{d1}=0.974615$, $c_1=0.002227,\;c_2=0.997773$, modal off-diagonal norm $6.94\times 10^{-18}$, $p=2$), shifting the primary weak degeneracy to $\omega_1^*=2.763131$ ($b_g=0.175733,\;g(2T)=0.001191$). Table~\ref{tab:bm1a_asymp} confirms both asymptotic laws of Theorem~\ref{thm:asym}: $\lambda_s z\to 0.556883$ vs.\ $-\xi_1=0.556868$ at $\omega=2.5$, and $|\lambda_s|^2 z=2.87555\times 10^{-3}$ vs.\ $(1+r)a_+^*g(2T)=2.87581\times 10^{-3}$ (rel.\ err.\ $9.1\times 10^{-5}$) at $\omega_1^*$, with $\operatorname{Re}\lambda_s$ crossing zero between $z=10^{-3}$ and $10^{-4}$.

\begin{table}[htbp]
\centering\small
\caption{Verification of near-grazing singular multiplier asymptotics for BM-1A ($\varepsilon=0.1$).}
\label{tab:bm1a_asymp}
\resizebox{\linewidth}{!}{%
\begin{tabular}{ccc|ccccc}
\toprule
\multicolumn{3}{c|}{Non-deg.\ $\omega=2.5$ ($-\xi_1=0.556868$)} & \multicolumn{5}{c}{Weakly deg.\ $\omega_1^*=2.763131$ (theory $2.87581\times 10^{-3}$)} \\
\cmidrule(r){1-3}\cmidrule(l){4-8}
$z$ & $\Delta=b_g-b$ & $\lambda_s z$ & $z$ & $|\lambda_s|$ & $\operatorname{Re}\lambda_s$ & $|\operatorname{Im}\lambda_s|$ & $|\lambda_s|^2 z$ \\
\midrule
$10^{-2}$ & $1.0826\mathrm{e}{-3}$ & $0.571235$ & $10^{-2}$ & $0.9770$ & $-0.5237$ & $0.8247$ & $9.5445\mathrm{e}{-3}$ \\
$10^{-3}$ & $1.0833\mathrm{e}{-4}$ & $0.558313$ & $10^{-3}$ & $1.5776$ & $-0.0595$ & $1.5765$ & $2.4889\mathrm{e}{-3}$ \\
$10^{-4}$ & $1.0833\mathrm{e}{-5}$ & $0.557013$ & $10^{-4}$ & $5.3364$ & $+0.0861$ & $5.3357$ & $2.8477\mathrm{e}{-3}$ \\
$10^{-5}$ & $1.0834\mathrm{e}{-6}$ & $0.556883$ & $10^{-5}$ & $16.9504$ & $+0.0980$ & $16.9501$ & $2.8732\mathrm{e}{-3}$ \\
--- & --- & --- & $10^{-6}$ & $53.6242$ & $+0.0992$ & $53.6241$ & $2.8756\mathrm{e}{-3}$ \\
\bottomrule
\end{tabular}
}
\end{table}

\begin{figure}[htbp]
\centering
\includegraphics[width=0.96\linewidth]{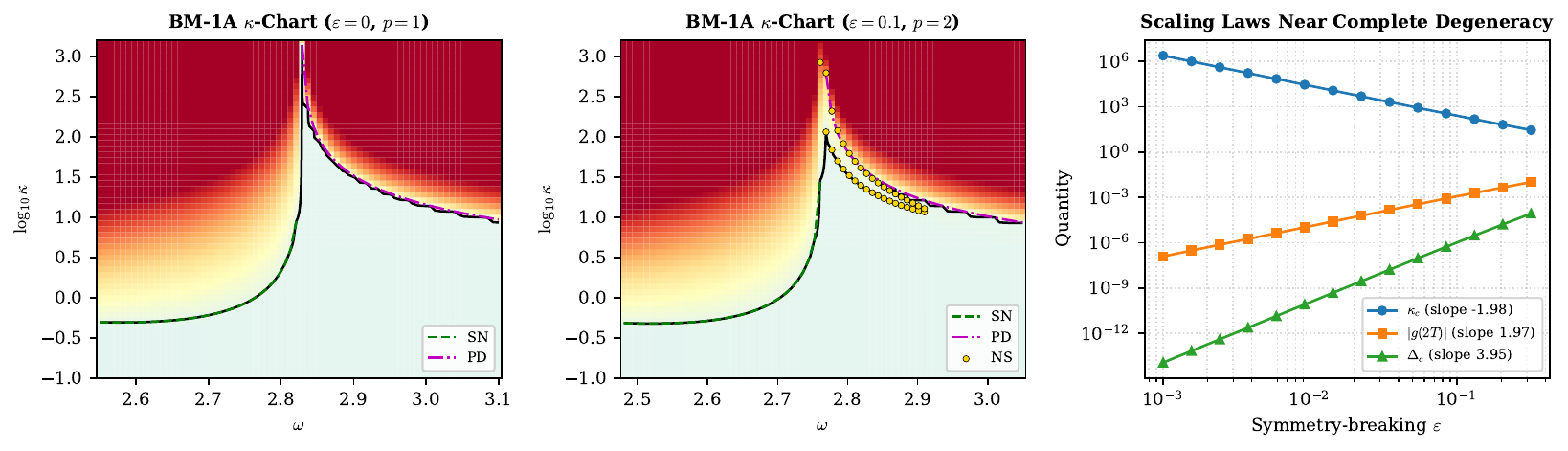}
\caption{BM-1A $\kappa$-charts contrasting complete degeneracy ($\varepsilon=0,\;p=1$) and weak degeneracy with NS cutoff ($\varepsilon=0.1,\;p=2,\;\kappa_{NS}=262.11$), alongside the 14-point symmetry-breaking scaling verification.}
\label{fig:bm1a_kchart}
\end{figure}

Figure~\ref{fig:bm1a_kchart} compares the $\kappa$-charts at $\varepsilon=0$ and $\varepsilon=0.1$. At $\varepsilon=0.1$, the NS curve truncates stability at $\kappa_{NS}=262.11$ ($\vartheta_{NS}=2.0588$, $z_c=5.120\times 10^{-3}$, $\Delta_c/b_g\approx 5.99\times 10^{-6}$). Across all 14 log-spaced points $\varepsilon\in[10^{-3},0.32]$ (Table~\ref{tab:bm1a_scaling}), fitted slopes $-1.975$, $+1.972$, $+1.978$, and $+3.952$ closely track the theoretical exponents $-2,+2,+2,+4$ of Eq.~\eqref{eq:scaling}, with $C_*\to 0.5660$ and $\vartheta_{NS}\to 2.0603\,\mathrm{rad}$.

\begin{table}[htbp]
\centering\small
\caption{Full 14-point symmetry-breaking scaling sweep for BM-1A ($\varepsilon\in[10^{-3},0.32]$).}
\label{tab:bm1a_scaling}
\resizebox{\linewidth}{!}{%
\begin{tabular}{cccccccc}
\toprule
$\varepsilon$ & $\omega_1^*(\varepsilon)$ & $\kappa_c$ & $\vartheta_{NS}$ & $|g(2T)|$ & $z_c$ & $\Delta_c$ & $C_*$ \\
\midrule
$1.000\mathrm{e}{-3}$ & $2.826590$ & $2.4668\mathrm{e}{6}$ & $2.0603$ & $1.275\mathrm{e}{-7}$ & $5.403\mathrm{e}{-7}$ & $1.185\mathrm{e}{-14}$ & $0.5660$ \\
$1.558\mathrm{e}{-3}$ & $2.826197$ & $1.0160\mathrm{e}{6}$ & $2.0603$ & $3.095\mathrm{e}{-7}$ & $1.312\mathrm{e}{-6}$ & $6.997\mathrm{e}{-14}$ & $0.5660$ \\
$2.429\mathrm{e}{-3}$ & $2.825584$ & $4.1852\mathrm{e}{5}$ & $2.0604$ & $7.513\mathrm{e}{-7}$ & $3.185\mathrm{e}{-6}$ & $4.122\mathrm{e}{-13}$ & $0.5659$ \\
$3.785\mathrm{e}{-3}$ & $2.824632$ & $1.7246\mathrm{e}{5}$ & $2.0604$ & $1.823\mathrm{e}{-6}$ & $7.730\mathrm{e}{-6}$ & $2.428\mathrm{e}{-12}$ & $0.5659$ \\
$5.900\mathrm{e}{-3}$ & $2.823153$ & $7.1097\mathrm{e}{4}$ & $2.0604$ & $4.421\mathrm{e}{-6}$ & $1.875\mathrm{e}{-5}$ & $1.428\mathrm{e}{-11}$ & $0.5658$ \\
$9.194\mathrm{e}{-3}$ & $2.820861$ & $2.9332\mathrm{e}{4}$ & $2.0604$ & $1.071\mathrm{e}{-5}$ & $4.547\mathrm{e}{-5}$ & $8.392\mathrm{e}{-11}$ & $0.5657$ \\
$1.433\mathrm{e}{-2}$ & $2.817319$ & $1.2115\mathrm{e}{4}$ & $2.0605$ & $2.593\mathrm{e}{-5}$ & $1.101\mathrm{e}{-4}$ & $4.919\mathrm{e}{-10}$ & $0.5655$ \\
$2.233\mathrm{e}{-2}$ & $2.811868$ & $5.0130\mathrm{e}{3}$ & $2.0605$ & $6.264\mathrm{e}{-5}$ & $2.663\mathrm{e}{-4}$ & $2.873\mathrm{e}{-9}$ & $0.5652$ \\
$3.480\mathrm{e}{-2}$ & $2.803544$ & $2.0799\mathrm{e}{3}$ & $2.0605$ & $1.508\mathrm{e}{-4}$ & $6.423\mathrm{e}{-4}$ & $1.669\mathrm{e}{-8}$ & $0.5647$ \\
$5.424\mathrm{e}{-2}$ & $2.790965$ & $8.6661\mathrm{e}{2}$ & $2.0602$ & $3.615\mathrm{e}{-4}$ & $1.544\mathrm{e}{-3}$ & $9.617\mathrm{e}{-8}$ & $0.5639$ \\
$8.454\mathrm{e}{-2}$ & $2.772271$ & $3.6340\mathrm{e}{2}$ & $2.0594$ & $8.600\mathrm{e}{-4}$ & $3.689\mathrm{e}{-3}$ & $5.473\mathrm{e}{-7}$ & $0.5625$ \\
$1.317\mathrm{e}{-1}$ & $2.745167$ & $1.5386\mathrm{e}{2}$ & $2.0572$ & $2.023\mathrm{e}{-3}$ & $8.741\mathrm{e}{-3}$ & $3.058\mathrm{e}{-6}$ & $0.5603$ \\
$2.053\mathrm{e}{-1}$ & $2.707279$ & $6.6081\mathrm{e}{1}$ & $2.0516$ & $4.678\mathrm{e}{-3}$ & $2.045\mathrm{e}{-2}$ & $1.664\mathrm{e}{-5}$ & $0.5565$ \\
$3.200\mathrm{e}{-1}$ & $2.657019$ & $2.8977\mathrm{e}{1}$ & $2.0389$ & $1.054\mathrm{e}{-2}$ & $4.696\mathrm{e}{-2}$ & $8.725\mathrm{e}{-5}$ & $0.5499$ \\
\midrule
Fitted slope (14 pts) & --- & $-1.975$ & --- & $+1.972$ & $+1.978$ & $+3.952$ & --- \\
\bottomrule
\end{tabular}
}
\end{table}

\begin{figure}[htbp]
\centering
\includegraphics[width=0.96\linewidth]{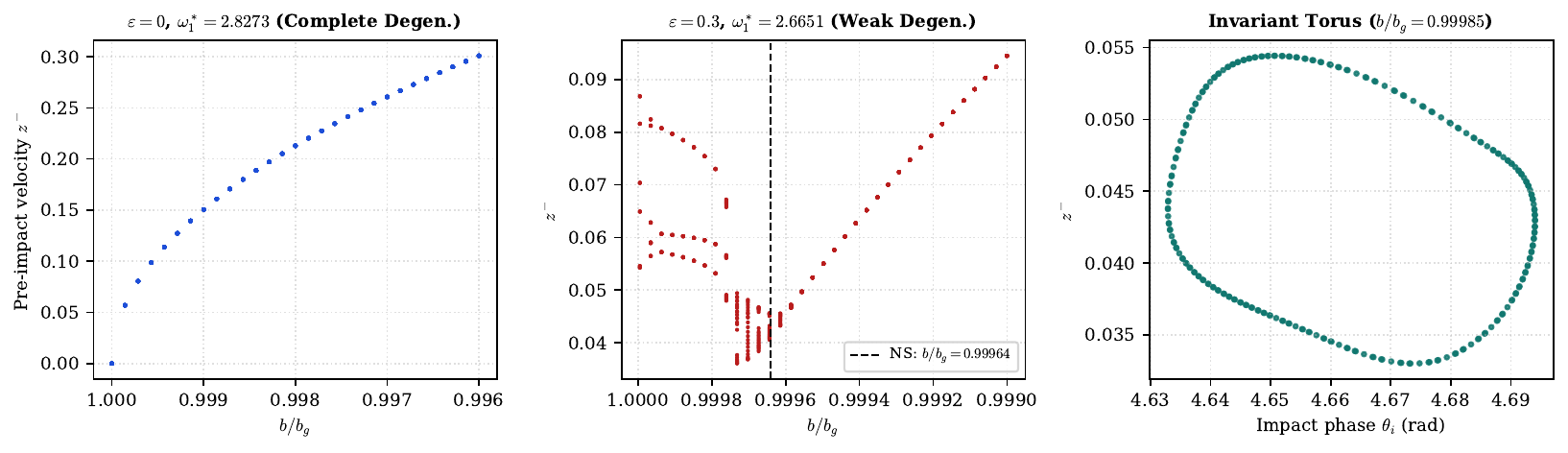}
\caption{Direct bifurcation comparison for BM-1A between $\varepsilon=0$ (continuous stable impact emergence) and $\varepsilon=0.3$ ($1:3$ locking and NS point at $b/b_g=0.99964$), plus the impact-section invariant torus at $b/b_g=0.99985$.}
\label{fig:bm1a_torus}
\end{figure}

At $\varepsilon=0.3$ ($\omega_1^*=2.665108,\;b_g=0.190995$), the NS cutoff widens to $\kappa_{NS}=32.616$ ($\vartheta_{NS}=2.0414\approx 2\pi/3$, $b/b_g=0.99964$). Figure~\ref{fig:bm1a_torus} shows a $1:3$ locking band followed by an invariant torus; at $b/b_g=0.99985$ (700 impacts, $\overline{\Delta t}=2.35759$), the 4D Lyapunov spectrum reads $\bm{\lambda}^{\mathrm{imp}}=[-0.00040,-0.02769,-0.13640,-0.53159]$ (sum $-0.69608$ vs.\ theory $-0.69655$, err.\ $4.79\times 10^{-4}$), confirming a grazing-induced quasiperiodic attractor.

\subsection{BM-1B: Adjacent-building pounding and exact linear branch verification}

BM-1B features non-classical damping (modal off-diagonal norm $0.007070$) with strongly participating modes ($\omega_{d1}=1.064535,\;\eta_1=0.034151,\;c_1=0.353757$; $\omega_{d2}=1.717509,\;\eta_2=0.057099,\;c_2=0.646243$; $p=2$). Over $\omega\in[0.25,2.5]$, we find 9 roots of $\xi_1=0$ (Appendix Table~\ref{tab:app_bm1b_roots}), 16 roots of $\xi_2=0$, and 13 branch-folding points $\sigma_1=0$ (Table~\ref{tab:bm1b_c1_roots}).

\begin{table}[htbp]
\centering\small
\caption{All 13 branch-folding codimension-two points ($\sigma_1=0$) for BM-1B over $\omega\in[0.25,2.5]$.}
\label{tab:bm1b_c1_roots}
\begin{tabular}{cccccc}
\toprule
No. & $\omega_c^*$ & $b_g$ & $\xi_1(\omega_c^*)$ & $\kappa_1(\omega_c^*)$ & $\sigma_1$ residual \\
\midrule
1 & $0.266531$ & $0.741404$ & $+0.002374$ & $-0.002990$ & $5.43\mathrm{e}{-16}$ \\
2 & $0.308928$ & $0.760621$ & $+0.001642$ & $-0.000980$ & $-1.33\mathrm{e}{-16}$ \\
3 & $0.351195$ & $0.783767$ & $-0.008777$ & $+0.012305$ & $1.85\mathrm{e}{-15}$ \\
4 & $0.397777$ & $0.814626$ & $-0.007646$ & $+0.003406$ & $3.76\mathrm{e}{-14}$ \\
5 & $0.429907$ & $0.839711$ & $+0.007808$ & $-0.008557$ & $2.28\mathrm{e}{-17}$ \\
6 & $0.463453$ & $0.869766$ & $+0.010930$ & $-0.003241$ & $-1.57\mathrm{e}{-16}$ \\
7 & $0.536337$ & $0.951935$ & $+0.077186$ & $-0.114361$ & $-2.62\mathrm{e}{-15}$ \\
8 & $0.695021$ & $1.264839$ & $-0.007749$ & $+0.002523$ & $5.11\mathrm{e}{-18}$ \\
9 & $0.865098$ & $2.195992$ & $+0.680397$ & $-0.959415$ & $-1.64\mathrm{e}{-13}$ \\
10 & $0.928074$ & $3.115244$ & $+0.018286$ & $+0.136116$ & $-4.42\mathrm{e}{-16}$ \\
11 & $1.062720$ & $12.625564$ & $-4.517904$ & $+7.391132$ & $1.60\mathrm{e}{-15}$ \\
12 & $1.379589$ & $1.515484$ & $+0.039466$ & $-0.267185$ & $-5.73\mathrm{e}{-16}$ \\
13 & $1.715956$ & $1.878470$ & $-1.879282$ & $+3.186793$ & $-9.05\mathrm{e}{-13}$ \\
\bottomrule
\end{tabular}
\end{table}

\begin{figure}[htbp]
\centering
\includegraphics[width=0.96\linewidth]{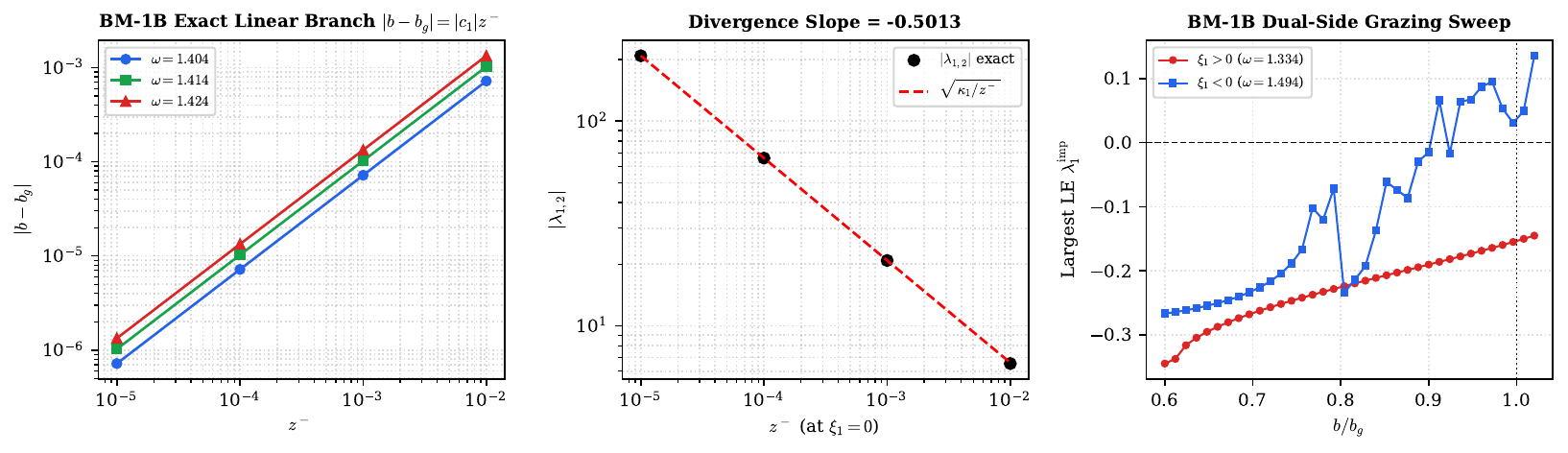}
\caption{BM-1B exact linear branch scaling, conjugate multiplier divergence slope ($-0.5013$) at $\omega^*=1.413646$, and dual-side Lyapunov exponent sweeps contrasting the PD side and SN side.}
\label{fig:bm1b_pounding}
\end{figure}

Table~\ref{tab:bm1b_branch} tests Theorems~\ref{thm:orbit} and~\ref{thm:laurent_bridge} across 12 cases surrounding $\omega^*=1.413646$ ($b_g=1.417373,\;a_+^*=2.832472,\;g(2T)=0.087932,\;\kappa_1=0.435863$). At $z_-=10^{-5}$, the linear-branch relative error drops to $1.49\times 10^{-6}$--$2.54\times 10^{-6}$. While $\omega_-$ and $\omega_+$ split into real multipliers below $z_-=10^{-4}$, $\omega^*$ retains a complex-conjugate pair diverging at slope $-0.50130$ (theory $-0.50000$). Dual 36-point sweeps (Fig.~\ref{fig:bm1b_pounding}) show stark asymmetry: the PD side ($\omega=1.333646$) stays purely periodic (max $\lambda_1^{\mathrm{imp}}=-0.14523$), whereas the SN side ($\omega=1.493646$) exhibits 27 periodic and 9 chaotic points (max $\lambda_1^{\mathrm{imp}}=+0.13550$).

\begin{table}[htbp]
\centering\small
\caption{Exact linear-branch and Laurent-expansion verification around $\omega^*=1.413646$ for BM-1B.}
\label{tab:bm1b_branch}
\resizebox{\linewidth}{!}{%
\begin{tabular}{lccccccc}
\toprule
Frequency ($\sigma_1$) & $z_-$ & Exact $b-b_g$ & Lin.\ rel.\ err. & $z_-\tr DP_W$ err. & $z_- p_2$ rel.\ err. & $\max|\lambda_i|$ & Dominant eig.\ / $\sqrt{\kappa_1/z_-}$ \\
\midrule
$\omega_-=1.403646$ & $1\mathrm{e}{-5}$ & $-7.1883\mathrm{e}{-7}$ & $2.54\mathrm{e}{-6}$ & $5.95\mathrm{e}{-7}$ & $4.33\mathrm{e}{-5}$ & $1435.9888$ & $-1435.9888+0.0000\mathrm{i}$ / --- \\
($\sigma_1=0.0719$) & $1\mathrm{e}{-4}$ & $-7.1885\mathrm{e}{-6}$ & $2.54\mathrm{e}{-5}$ & $5.70\mathrm{e}{-6}$ & $4.16\mathrm{e}{-4}$ & $126.7545$ & $-126.7545+0.0000\mathrm{i}$ / --- \\
 & $1\mathrm{e}{-3}$ & $-7.1901\mathrm{e}{-5}$ & $2.54\mathrm{e}{-4}$ & $5.70\mathrm{e}{-5}$ & $4.16\mathrm{e}{-3}$ & $14.8993$ & $-6.7783+13.2681\mathrm{i}$ / --- \\
 & $1\mathrm{e}{-2}$ & $-7.2065\mathrm{e}{-4}$ & $2.53\mathrm{e}{-3}$ & $5.70\mathrm{e}{-4}$ & $4.16\mathrm{e}{-2}$ & $4.7012$ & $-0.2401+4.6950\mathrm{i}$ / --- \\
\midrule
$\omega^*=1.413646$ & $1\mathrm{e}{-5}$ & $-1.0237\mathrm{e}{-6}$ & $1.86\mathrm{e}{-6}$ & $1.99\mathrm{e}{-7}$ & $1.78\mathrm{e}{-5}$ & $208.7720$ & $+0.2262+208.7719\mathrm{i}$ / $208.7734$ \\
($\sigma_1=0.1024$) & $1\mathrm{e}{-4}$ & $-1.0237\mathrm{e}{-5}$ & $1.86\mathrm{e}{-5}$ & $1.99\mathrm{e}{-6}$ & $2.38\mathrm{e}{-4}$ & $66.0136$ & $+0.2263+66.0132\mathrm{i}$ / $66.0199$ \\
 & $1\mathrm{e}{-3}$ & $-1.0239\mathrm{e}{-4}$ & $1.85\mathrm{e}{-4}$ & $1.99\mathrm{e}{-5}$ & $2.38\mathrm{e}{-3}$ & $20.8572$ & $+0.2267+20.8560\mathrm{i}$ / $20.8773$ \\
 & $1\mathrm{e}{-2}$ & $-1.0256\mathrm{e}{-3}$ & $1.85\mathrm{e}{-3}$ & $1.99\mathrm{e}{-4}$ & $2.38\mathrm{e}{-2}$ & $6.5383$ & $+0.2309+6.5342\mathrm{i}$ / $6.6020$ \\
\midrule
$\omega_+=1.423646$ & $1\mathrm{e}{-5}$ & $-1.3340\mathrm{e}{-6}$ & $1.49\mathrm{e}{-6}$ & $1.83\mathrm{e}{-7}$ & $1.73\mathrm{e}{-5}$ & $1642.7132$ & $+1642.7132+0.0000\mathrm{i}$ / --- \\
($\sigma_1=0.1334$) & $1\mathrm{e}{-4}$ & $-1.3340\mathrm{e}{-5}$ & $1.49\mathrm{e}{-5}$ & $1.84\mathrm{e}{-6}$ & $1.73\mathrm{e}{-4}$ & $111.3030$ & $+111.3030+0.0000\mathrm{i}$ / --- \\
 & $1\mathrm{e}{-3}$ & $-1.3342\mathrm{e}{-4}$ & $1.49\mathrm{e}{-4}$ & $1.84\mathrm{e}{-5}$ & $1.73\mathrm{e}{-3}$ & $25.1839$ & $+8.5331+23.6942\mathrm{i}$ / --- \\
 & $1\mathrm{e}{-2}$ & $-1.3360\mathrm{e}{-3}$ & $1.49\mathrm{e}{-3}$ & $1.84\mathrm{e}{-4}$ & $1.73\mathrm{e}{-2}$ & $7.9062$ & $+0.9705+7.8465\mathrm{i}$ / --- \\
\bottomrule
\end{tabular}
}
\end{table}

\subsection{BM-1C: 3-DOF internally impacting gear chain ($p=3$)}

In BM-1C, non-classical damping (modal off-diagonal norm $0.02130$) couples three active modes ($p=3$, complete-degeneracy codimension $4$) listed in Table~\ref{tab:bm1c_modal}. Ten $m=1$ weak-degeneracy roots appear over $\omega\in[0.25,2.8]$ (Appendix Table~\ref{tab:app_bm1c_roots}).

\begin{table}[htbp]
\centering\small
\caption{Modal parameters and relative-displacement participation weights for 3-DOF BM-1C.}
\label{tab:bm1c_modal}
\begin{tabular}{ccccc}
\toprule
Mode $k$ & $\omega_k$ & $\eta_k$ & $\omega_{dk}$ & Weight $c_k$ \\
\midrule
1 & $0.932807$ & $0.017409$ & $0.932644$ & $0.007610$ \\
2 & $1.485709$ & $0.049199$ & $1.484895$ & $0.679854$ \\
3 & $2.668809$ & $0.118392$ & $2.666181$ & $0.312536$ \\
\bottomrule
\end{tabular}
\end{table}

\begin{figure}[htbp]
\centering
\includegraphics[width=0.96\linewidth]{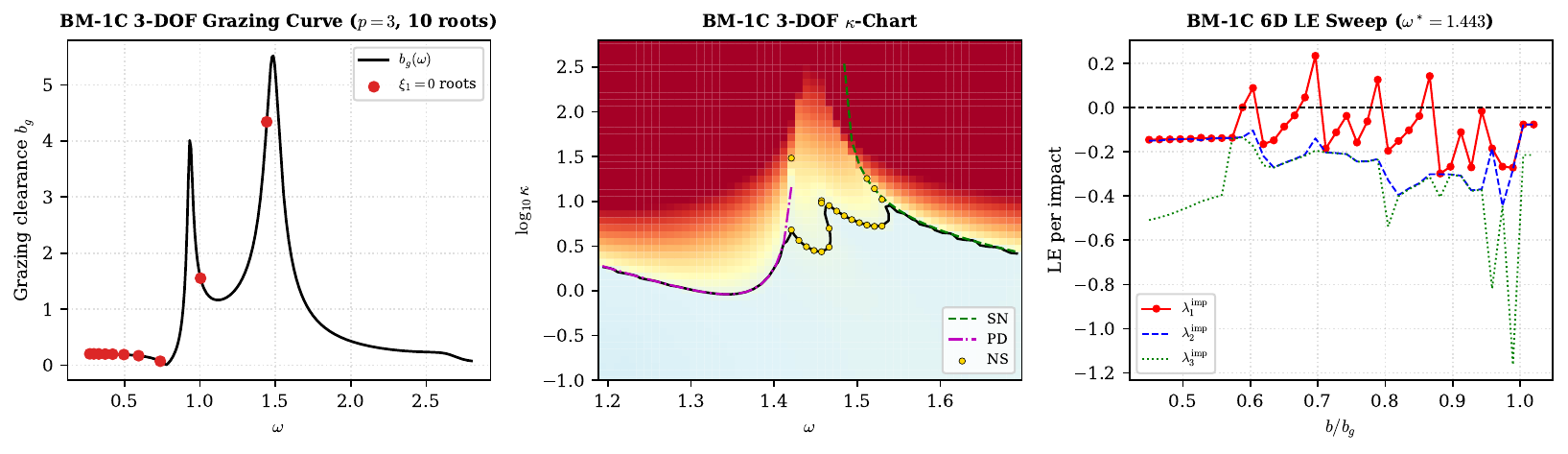}
\caption{BM-1C (3-DOF, $p=3$) grazing curve with 10 weak-degeneracy roots, 6th-order $\kappa$-chart (NS cutoff $\kappa_{NS}=2.9370$), and 6D QR Lyapunov spectrum sweep at $\omega^*=1.443339$.}
\label{fig:bm1c_3dof}
\end{figure}

At the highest-frequency root $\omega^*=1.443339$ ($b_g=4.341766,\;a_+^*=9.044891,\;g(2T)=0.069333,\;\xi_1'=-32.0804$), the 6th-order characteristic equation locates the NS cutoff at $\kappa_{NS}=2.9370$ ($\vartheta_{NS}=2.2209$). Table~\ref{tab:bm1c_asymp} tracks the diverging conjugate pair across $z\in\{10^{-2},\dots,10^{-5}\}$ (slope $-0.50045$, rel.\ err.\ $6.68\times 10^{-6}$ at $z=10^{-5}$ against theory $1.128805$). Figure~\ref{fig:bm1c_3dof} displays the grazing curve, 6th-order $\kappa$-chart, and 38-point 6D Lyapunov sweep (30 periodic, 1 quasiperiodic/bifurcating, 5 chaotic, 2 non-impacting; max $\lambda_1^{\mathrm{imp}}=+0.23513$). Two 1200-impact verifications appear in Table~\ref{tab:bm1c_le6}.

\begin{table}[htbp]
\centering\small
\caption{Weak-degeneracy conjugate-multiplier asymptotics at $\omega^*=1.443339$ for 3-DOF BM-1C.}
\label{tab:bm1c_asymp}
\begin{tabular}{cccccc}
\toprule
$z$ & $|\lambda_s|$ & $\operatorname{Re}\lambda_s$ & $|\operatorname{Im}\lambda_s|$ & $|\lambda_s|^2 z$ & Rel.\ err.\ (vs.\ $1.128805$) \\
\midrule
$1\mathrm{e}{-2}$ & $10.5889$ & $-0.3618$ & $10.5827$ & $1.121242$ & $6.70\mathrm{e}{-3}$ \\
$1\mathrm{e}{-3}$ & $33.5865$ & $-0.3604$ & $33.5845$ & $1.128051$ & $6.68\mathrm{e}{-4}$ \\
$1\mathrm{e}{-4}$ & $106.2417$ & $-0.3602$ & $106.2411$ & $1.128730$ & $6.68\mathrm{e}{-5}$ \\
$1\mathrm{e}{-5}$ & $335.9758$ & $-0.3602$ & $335.9756$ & $1.128797$ & $6.68\mathrm{e}{-6}$ \\
\bottomrule
\end{tabular}
\end{table}

\begin{table}[htbp]
\centering\small
\caption{Long-time 6D Lyapunov spectra (1200 impacts) and exact dissipation check for BM-1C ($\omega^*=1.443339$).}
\label{tab:bm1c_le6}
\resizebox{\linewidth}{!}{%
\begin{tabular}{lcccc}
\toprule
Regime & Sorted 6D $\lambda_i^{\mathrm{imp}}$ spectrum & $\lambda_1^{\mathrm{time}}$ & $\overline{\Delta t}$ & Measured / theory / err. \\
\midrule
Periodic $b=2.170883$ & $[-0.14085,\,-0.14110,\,-0.46164,\,-0.46457,\,-0.82695,\,-0.82721]$ & $-0.02157$ & $6.52984$ & $-2.862329$ / $-2.862329$ / $3.55\times 10^{-14}$ \\
Chaotic $b=3.023982$ & $[+0.24588,\,-0.13996,\,-0.19889,\,-0.55891,\,-1.16148,\,-1.32945]$ & $+0.03374$ & $7.28812$ & $-3.142811$ / $-3.142892$ / $8.03\times 10^{-5}$ \\
\bottomrule
\end{tabular}
}
\end{table}

\subsection{Solver efficiency ablation, clearance-design guidance, and limitations}

\begin{figure}[htbp]
\centering
\includegraphics[width=0.94\linewidth]{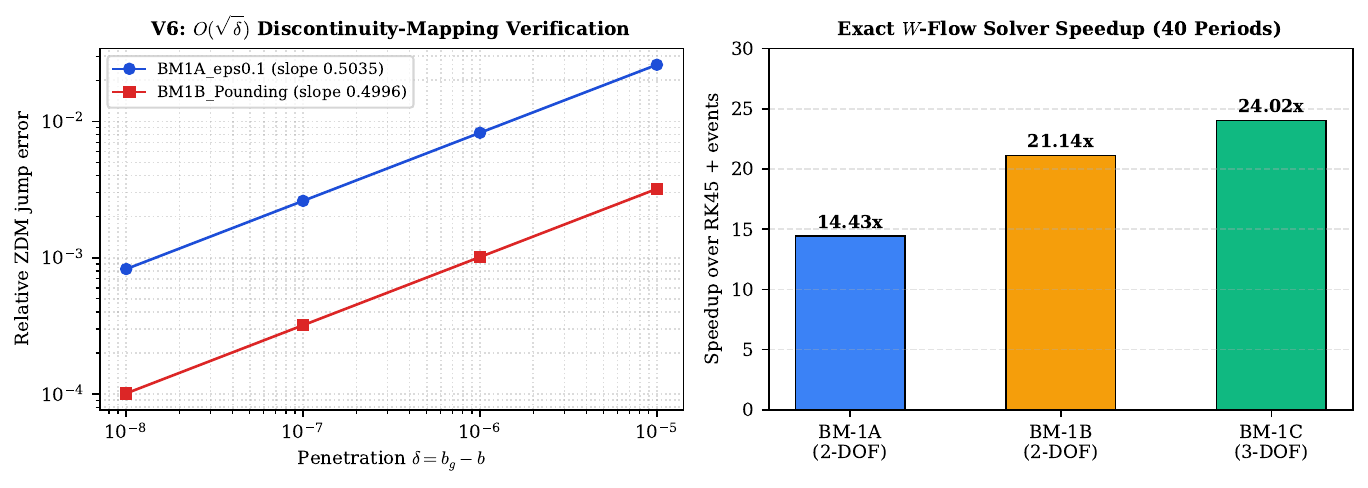}
\caption{V6 square-root discontinuity-mapping convergence (left) and solver speedup of the piecewise-exponential $W$-solver relative to RK45 with events (right).}
\label{fig:verify_eff}
\end{figure}

Table~\ref{tab:efficiency} and Fig.~\ref{fig:verify_eff} benchmark Algorithm~\ref{alg:exact_sim} against adaptive \texttt{scipy.integrate.solve\_ivp} (RK45 with root-finding events) over 40 forcing periods. Matching impact counts identically with final-state relative differences of $4.00\times 10^{-10}$--$3.05\times 10^{-9}$, the piecewise-exponential $W$-solver accelerates integration by $14.43\times$ (BM-1A), $21.14\times$ (BM-1B), and $24.02\times$ (BM-1C, 3-DOF). After a single $O((2n)^3)$ eigendecomposition setup, each free-flight step performs one $O((2n)^2)$ matrix--vector multiply without RK45 adaptive step rejections.

\begin{table}[htbp]
\centering\small
\caption{Efficiency ablation over 40 forcing periods: piecewise-exponential $W$-solver vs.\ RK45 with events.}
\label{tab:efficiency}
\resizebox{\linewidth}{!}{%
\begin{tabular}{lcccccc}
\toprule
Benchmark & $(\omega,\,b)$ & Impacts (exact/RK45) & Exact / ms & RK45 / ms & Speedup & Rel.\ state diff. \\
\midrule
BM-1A (2-DOF) & $(2.500000,\,0.185725)$ & $40$ / $40$ & $28.05$ & $404.63$ & $14.43\times$ & $4.00\times 10^{-10}$ \\
BM-1B (2-DOF) & $(1.320000,\,1.425376)$ & $40$ / $40$ & $37.94$ & $802.12$ & $21.14\times$ & $2.73\times 10^{-9}$ \\
BM-1C (3-DOF) & $(1.440000,\,3.366457)$ & $14$ / $14$ & $31.75$ & $762.54$ & $24.02\times$ & $3.05\times 10^{-9}$ \\
\bottomrule
\end{tabular}
}
\end{table}

Three practical clearance-design conclusions emerge: (1) under $\Delta_c\propto\varepsilon^4$, a $10\%$ mass mismatch in symmetric impact pairs confines the grazing torus layer to $\Delta_c/b_g\approx 6\times 10^{-6}$, while larger mismatch ($\varepsilon\ge 0.3$) visibly widens the $1:3$ locked and torus bands; (2) seismic-gap sizing for adjacent structures must account for $\sigma_1<0$ fold-over orbits coexisting above $b_g$, and stay away from the chaotic SN side of dominant weak degeneracies ($9/36$ chaotic points vs.\ $0/36$ on the PD side); and (3) for 3-DOF gear chains ($p=3$), tuning for codimension-4 complete degeneracy is impractical, making the 6th-order $\kappa$-chart NS margin $\kappa_{NS}$ the direct design metric. Method limitations include the requirement of linear time-invariant free-flight dynamics for closed-form orbits and characteristic polynomials, single-gap unilateral restriction, and neglect of finite contact duration in very soft impacts.

\section{Conclusions}

We established a unified center-of-mass--relative coordinate theory for codimension-two grazing bifurcations and complete degeneracy in general $n$-DOF unilateral rigid impact pairs:
\begin{enumerate}[leftmargin=2em,itemsep=2pt]
  \item Unimodular $W$-coordinates preserve $|\det\mathbf{S}_W|=\det\mathbf{T}_W=1$ and simultaneously diagonalize $\mathbf{M}_W$ and $Dg_W=\diag(1,-r,1,\dots,1)$, eliminating all off-diagonal restitution couplings.
  \item The indicator $\xi_n=(1+r)a_+^*g(nT)$ is strictly invariant across absolute, semi-relative, and $W$ frames with $\mathrm{PDM}=\mathrm{ZDM}$. The exact characteristic equation $P_n(\lambda)+(1+r)\kappa N_n(\lambda)=0$ bridges identically to the four-stage Laurent coefficient $\kappa_m(\omega^*)$ (errors $2.51\times 10^{-16}$--$6.49\times 10^{-15}$).
  \item For $p\ge 2$ participating modes, $\xi_n=0$ is only weakly degenerate with $O(z^{-1/2})$ diverging multipliers; complete degeneracy demands $g(jnT)=0$ ($j\le 2n$) and has codimension $p+1$.
  \item Numerical benchmarks confirm symmetry-breaking exponents $-1.975/+1.972/+1.978/+3.952$, adjacent-pounding linear branches to $1.49\times 10^{-6}$--$2.54\times 10^{-6}$, 3-DOF 6D Lyapunov dissipation laws to $3.55\times 10^{-14}$--$8.03\times 10^{-5}$, and $14.43\times$--$24.02\times$ solver speedups.
\end{enumerate}

\section*{CRediT authorship contribution statement}
\textbf{Yumu Lu}: Conceptualization, Methodology, Software, Validation, Formal analysis, Investigation, Visualization, Writing -- original draft, Writing -- review \& editing.

\section*{Declaration of competing interest}
The author declares that he has no known competing financial interests or personal relationships that could have appeared to influence the work reported in this paper.

\section*{Funding}
This research received no specific grant from any funding agency in the public, commercial, or not-for-profit sectors.

\section*{Data availability}
The complete Python reproduction script, numerical JSON results, and vector figures generated in this study are available from the corresponding author upon reasonable request.

\appendix
\section{Supplementary proofs, explicit matrices, and weak-degeneracy root listings}

\subsection{Induction proof of Lemma~\ref{lem:markov}}\label{app:markov}
Define $\bm{\ell}_j=\mathbf{e}_x^\top\mathbf{E}_n(\mathbf{S}_0\mathbf{E}_n)^{j-1}$, $h_j=\bm{\ell}_j\widehat{\mathbf{w}}_W$, and $k_j=\bm{\ell}_j\mathbf{A}_W\widehat{\mathbf{w}}_W$. Substituting Eq.~\eqref{eq:saltation_W} into $\bm{\ell}_{j+1}=\bm{\ell}_j\mathbf{S}_0\mathbf{E}_n$ and using $\mathbf{A}_W\mathbf{E}_n=\mathbf{E}_n\mathbf{A}_W$ yields
\begin{equation*}
\bm{\ell}_{j+1}=\bm{\ell}_j\mathbf{E}_n-(1+r)\bigl(h_j\,\mathbf{e}_x^\top\mathbf{A}_W\mathbf{E}_n+k_j\,\mathbf{e}_x^\top\mathbf{E}_n\bigr).
\end{equation*}
For $j=1$, $h_1=g(nT)$ and $k_1=\dot{g}(nT)$. For $j=2$, right-multiplying by $\widehat{\mathbf{w}}_W$ gives $h_2=g(2nT)-2(1+r)g(nT)\dot{g}(nT)$. By induction, $\bm{\ell}_j=\mathbf{e}_x^\top\mathbf{E}_n^j+\sum_{i=1}^{j-1}(\alpha_{ji}\mathbf{e}_x^\top\mathbf{E}_n^i+\beta_{ji}\mathbf{e}_x^\top\mathbf{A}_W\mathbf{E}_n^i)$, where every $\beta_{ji}$ carries at least one factor $h_s$ ($s<j$) and every $\alpha_{ji}$ multiplies $g(inT)$ upon right-multiplication by $\widehat{\mathbf{w}}_W$. Thus $g(inT)=h_i=0$ for all $i<j$ forces $h_j=g(jnT)$, establishing $h_1=\cdots=h_K=0\iff g(nT)=\cdots=g(KnT)=0$.

\subsection{Explicit matrices in $W$-coordinates}
For $n=2$, the lifted transformation, its inverse, and the exact base saltation matrix $\mathbf{S}_0^{(W)}$ read
\begin{equation*}
\mathbf{T}_W^{(2)}=\begin{bmatrix}-1&0&1&0\\0&-1&0&1\\\alpha_1&0&\alpha_2&0\\0&\alpha_1&0&\alpha_2\end{bmatrix},\qquad
\bigl(\mathbf{T}_W^{(2)}\bigr)^{-1}=\begin{bmatrix}-\alpha_2&0&1&0\\0&-\alpha_2&0&1\\\alpha_1&0&1&0\\0&\alpha_1&0&1\end{bmatrix},
\end{equation*}
\begin{equation*}
\mathbf{S}_0^{(W)}=\begin{bmatrix}-r&0&0&0\\-(1+r)A_{22}&-r&0&0\\0&0&1&0\\-(1+r)A_{42}&0&0&1\end{bmatrix},
\end{equation*}
where $\mathbf{A}_W\widehat{\mathbf{w}}_W=(1,A_{22},0,A_{42})^\top$ is the second column of $\mathbf{A}_W$. On $\Sigma^-$, the unimodular matrix transforming tangent perturbations $(\delta z^-,\delta q_c,\delta v_c,\delta\theta)^\top$ to $(\delta z^-,\delta x_1,\delta v_1,\delta\theta)^\top$ is
\begin{equation*}
\mathbf{C}_{W\to\mathrm{rel}}=\begin{bmatrix}1&0&0&0\\0&1&0&0\\-\alpha_2&0&1&0\\0&0&0&1\end{bmatrix},\qquad \det\mathbf{C}_{W\to\mathrm{rel}}=1.
\end{equation*}
Transformed matrices for all three benchmarks are:
\begin{itemize}[leftmargin=2em,itemsep=2pt]
  \item \textbf{BM-1A ($\varepsilon=0.1$)}: $\alpha_1=0.476190,\;\alpha_2=0.523810,\;\tr(\mathbf{A}_W)=-0.114545$,\\
  $\mathbf{M}_W=\diag(0.523810,2.100000)$, $\mathbf{F}_W=[0.523810,-1.000000]^\top$,
  \begin{equation*}
  \mathbf{K}_W^{(\mathrm{1A})}=\begin{bmatrix}1.001134&-0.047619\\-0.047619&2.000000\end{bmatrix},\qquad
  \mathbf{C}_W^{(\mathrm{1A})}=\begin{bmatrix}0.040045&-0.001905\\-0.001905&0.080000\end{bmatrix}.
  \end{equation*}
  \item \textbf{BM-1B}: $\tr(\mathbf{A}_W)=-0.182500$, $\mathbf{M}_W=\diag(0.444444,1.800000)$, $\mathbf{F}_W=[-0.250000,1.350000]^\top$,
  \begin{equation*}
  \mathbf{K}_W^{(\mathrm{1B})}=\begin{bmatrix}1.026543&0.777778\\0.777778&3.200000\end{bmatrix},\qquad
  \mathbf{C}_W^{(\mathrm{1B})}=\begin{bmatrix}0.046543&0.017778\\0.017778&0.140000\end{bmatrix}.
  \end{equation*}
  \item \textbf{BM-1C (3-DOF)}: $\tr(\mathbf{A}_W)=-0.370000$, $\mathbf{M}_W=\diag(0.333333,1.500000,0.400000)$, $\mathbf{F}_W=[-0.200000,1.200000,0.000000]^\top$,
  \begin{equation*}
  \begin{aligned}
  \mathbf{K}_W^{(\mathrm{1C})}&=\begin{bmatrix}1.244444&0.466667&-0.800000\\0.466667&2.200000&-1.200000\\-0.800000&-1.200000&2.000000\end{bmatrix},\\[4pt]
  \mathbf{C}_W^{(\mathrm{1C})}&=\begin{bmatrix}0.053333&0.010000&-0.026667\\0.010000&0.090000&-0.040000\\-0.026667&-0.040000&0.060000\end{bmatrix}.
  \end{aligned}
  \end{equation*}
\end{itemize}

\subsection{Complete $m=1$ weak-degeneracy root listings}

Tables~\ref{tab:app_bm1b_roots} and~\ref{tab:app_bm1c_roots} record all $m=1$ weak-degeneracy roots for BM-1A ($\varepsilon=0.1$), BM-1B, and BM-1C.

\begin{table}[htbp]
\centering\small
\caption{All $m=1$ weak-degeneracy roots for BM-1A ($\varepsilon=0.1$, 6 roots) and BM-1B (9 roots).}
\label{tab:app_bm1b_roots}
\resizebox{\linewidth}{!}{%
\begin{tabular}{cccc|cccc}
\toprule
\multicolumn{4}{c|}{BM-1A ($\varepsilon=0.1$, $\omega\in[0.4,3.5]$)} & \multicolumn{4}{c}{BM-1B ($\omega\in[0.25,2.5]$)} \\
\cmidrule(r){1-4}\cmidrule(l){5-8}
$\omega^*$ & $b_g$ & $\xi_1$ res. & $g(2T)$ & $\omega^*$ & $b_g$ & $\xi_1$ res. & $g(2T)$ \\
\midrule
$0.460975$ & $0.555019$ & $9.74\mathrm{e}{-14}$ & $-0.00003$ & $0.273909$ & $0.744483$ & $-3.39\mathrm{e}{-18}$ & $-0.07592$ \\
$0.553230$ & $0.582221$ & $-3.92\mathrm{e}{-14}$ & $-0.00260$ & $0.308370$ & $0.760343$ & $-2.22\mathrm{e}{-14}$ & $-0.01908$ \\
$0.691476$ & $0.635678$ & $-5.03\mathrm{e}{-15}$ & $-0.00293$ & $0.348558$ & $0.782196$ & $-1.91\mathrm{e}{-16}$ & $+0.02250$ \\
$0.921694$ & $0.601185$ & $4.81\mathrm{e}{-14}$ & $+0.00226$ & $0.402397$ & $0.818029$ & $2.19\mathrm{e}{-16}$ & $+0.09603$ \\
$1.381997$ & $9.851909$ & $-1.61\mathrm{e}{-14}$ & $+0.00441$ & $0.554867$ & $0.977357$ & $-7.31\mathrm{e}{-18}$ & $-0.03529$ \\
$2.763131$ & $0.175733$ & $-1.97\mathrm{e}{-16}$ & $+0.00119$ & $0.695898$ & $1.267390$ & $1.83\mathrm{e}{-16}$ & $+0.01235$ \\
--- & --- & --- & --- & $0.929295$ & $3.140972$ & $-8.35\mathrm{e}{-14}$ & $+0.03843$ \\
--- & --- & --- & --- & $1.302280$ & $1.892520$ & $1.06\mathrm{e}{-13}$ & $-0.34389$ \\
--- & --- & --- & --- & $1.413646$ & $1.417373$ & $-5.35\mathrm{e}{-14}$ & $+0.08793$ \\
\bottomrule
\end{tabular}
}
\end{table}

\begin{table}[htbp]
\centering\small
\caption{All 10 $m=1$ weak-degeneracy roots for 3-DOF BM-1C ($p=3$) classified by Proposition~\ref{prop:g2nT_sign}.}
\label{tab:app_bm1c_roots}
\resizebox{\linewidth}{!}{%
\begin{tabular}{ccccccc}
\toprule
No. & $\omega^*$ & $b_g$ & $\xi_1$ res. & $\xi_1'(\omega^*)$ & $g(2T)$ & Instability type \\
\midrule
1 & $0.270128$ & $0.203261$ & $4.63\mathrm{e}{-18}$ & $+0.4756$ & $-0.00438$ & Real pair \\
2 & $0.297085$ & $0.202746$ & $5.56\mathrm{e}{-15}$ & $-0.6160$ & $+0.00168$ & Conjugate focus \\
3 & $0.329736$ & $0.201916$ & $-8.59\mathrm{e}{-17}$ & $+0.5392$ & $-0.00043$ & Real pair \\
4 & $0.372037$ & $0.200393$ & $1.28\mathrm{e}{-17}$ & $-0.7002$ & $-0.00768$ & Real pair \\
5 & $0.421932$ & $0.197677$ & $4.72\mathrm{e}{-17}$ & $+0.7806$ & $+0.02344$ & Conjugate focus \\
6 & $0.496205$ & $0.190665$ & $-5.91\mathrm{e}{-15}$ & $-0.6837$ & $-0.02482$ & Real pair \\
7 & $0.593895$ & $0.170820$ & $8.16\mathrm{e}{-17}$ & $+0.9640$ & $+0.00263$ & Conjugate focus \\
8 & $0.737415$ & $0.072336$ & $5.90\mathrm{e}{-18}$ & $-0.2978$ & $+0.04549$ & Conjugate focus \\
9 & $1.004551$ & $1.552468$ & $1.71\mathrm{e}{-15}$ & $+9.9206$ & $-0.04964$ & Real pair \\
10 & $1.443339$ & $4.341766$ & $3.26\mathrm{e}{-13}$ & $-32.0804$ & $+0.06933$ & Conjugate focus \\
\bottomrule
\end{tabular}
}
\end{table}

\end{document}